\documentclass[11pt]{article}

\usepackage[left=1in,top=1in,right=1in,bottom=1in,nohead]{geometry}
\usepackage{url,subcaption,latexsym,amsmath,amssymb, amsfonts,enumitem, epsfig, graphics,times, amsthm, mathtools, bbm}
\usepackage[normalem]{ulem}
\numberwithin{equation}{section}
\usepackage{comment}
\usepackage{soul}
\usepackage[usenames,dvipsnames]{xcolor}
\usepackage[english]{babel}
\usepackage{tikz}
\usetikzlibrary{positioning}
\usepackage{graphicx}
\usepackage{caption}
\usepackage{float}
\usepackage[colorlinks]{hyperref}

\newtheorem{definition}{Definition}[section]
\newtheorem{theorem}{Theorem}[section]
\newtheorem{corollary}[theorem]{Corollary}
\newtheorem{proposition}[theorem]{Proposition}
\newtheorem{lemma}[theorem]{Lemma}
\newtheorem{remark}[theorem]{Remark}

\def\root{r}
\def\mT{\mathcal T}
\def\M{\mathcal{M}}

\title{Stochastic Copolymerization with Finite Memory and Block Reactions}

\author{
Jingyi Ma\thanks{Department of Mathematics, University of
  Wisconsin-Madison, USA.  jma276@wisc.edu.  Corresponding author.}
\and
Praful Gagrani\thanks{Institute of Industrial Science, The University of Tokyo, Japan. praful@sat.t.u-tokyo.ac.jp }
}
\begin{document}

\maketitle

\begin{abstract} 
Copolymer growth often depends on the local sequence near the growing tip, which influences both attachment and detachment event probabilities. We study a class of stochastic copolymerization models in which blocks of $b$ monomers attach or detach at rates depending on the block involved and the $a$ monomers immediately preceding it. We introduce an overlapping-block representation and formulate the dynamics as a continuous-time Markov chain on an infinite rooted tree with finitely many cone types. We characterize positive recurrence, null recurrence, and transience in terms of the spectral radius of a finite matrix constructed from the reaction rates. In the transient regime, we establish almost-sure convergence of the monomer proportions and polymer growth velocity, and give formulas for both quantities using an associated finite Markov chain. We illustrate the general framework with a model of persistent polymer copying, recovering its recurrence criteria, limiting composition, and asymptotic growth velocity for the process.

     {\bf Keywords: Continuous-time Markov chain; stochastic copolymerization; sequence-dependent kinetics; random walks on trees; polymer growth} 

     {\bf MSC: 60J27, 92C40, 60J20, 82C99} 
\end{abstract}

\section{Introduction}
\label{sec:introduction}

From the synthesis of RNA to the assembly of actin filaments, living systems build functional structures through the successive addition of molecular subunits \cite{abbondanzieri2005direct,kuhn2005real}. For polymers composed of multiple monomer types, both the growth dynamics and the resulting sequence matter: together, they determine how molecular structures are assembled and how biological information is stored and transmitted. Copolymerization provides a natural setting for studying how local reaction rules shape these properties. Single-molecule experiments now resolve the incorporation of individual monomers into synthetic copolymers and reveal temporal correlations in their growth kinetics \cite{ye2024optical}. These observations sharpen a fundamental question: how do stochastic attachment and detachment events give rise to reproducible growth rates and sequence statistics? Here, we address this question for copolymerization with finite sequence memory and block attachment and detachment.

The connection between stochastic copolymerization, sequence information, and nonequilibrium thermodynamics was developed by Andrieux and Gaspard \cite{andrieux2008nonequilibrium} and subsequently explored by Esposito and coauthors \cite{esposito2010extracting}. In the simplest models, individual monomers attach to and detach from the polymer tip at rates depending only on the type of monomer added or removed. Even in this simple setting, counterintuitive dynamics can arise. For example, a polymer can sustain growth even when the attachment rate of each monomer type is lower than its detachment rate \cite{andrieux2008nonequilibrium,esposito2010extracting}.
Intuitively, this is because any monomer type can
attach, whereas only the terminal monomer can detach.
More generally, understanding polymer growth requires
accounting for both reaction energetics and the
statistics of the sequences produced.

In many biological processes, attachment and detachment rates
depend on the identities of several monomers near the growing tip.
To describe such sequence dependence, let $b$ denote the number
of monomers attached or detached in a single reaction and $a$
the number of immediately preceding monomers that influence
the reaction rates.
Gaspard and Andrieux~\cite{gaspard2014kinetics} studied the case $a=1$, $b=1$, and Gaspard~\cite{gaspard2016kinetics} subsequently extended the analysis to arbitrary finite memory, $a \geq 1$, $b=1$. In a separate paper, Gaspard~\cite{gaspard2016growth}
derived a system of self-consistent equations for
the partial velocities in the steady-growth regime.
The derivation assumes an asymptotic factorization of
the sequence probabilities into a time-dependent length
distribution and time-independent sequence statistics
\cite[Eqs.~(35)--(36)]{gaspard2016growth}.

Template-directed synthesis provides a biological motivation
for these models. During transcription, RNA polymerase (RNAP) adds nucleotides to the RNA $3'$ end according to the DNA template. The newly synthesized RNA remains paired with the template over a short region, typically eight to nine base pairs, while the older RNA separates from the DNA and exits the enzyme \cite{gnatt2002elongation}. 
As synthesis proceeds, this region
moves along the template: new RNA--DNA contacts form near
the active site, and older contacts are released behind it.
Interactions within and around this region can influence
subsequent reaction rates, motivating a description in which
the terminal sequence acts as a finite memory. The effective
memory length is a modeling choice, however, and need not
coincide with either the hybrid length or the full RNAP
footprint. Moreover, a heterogeneous template can make the
rates depend explicitly on position. The homogeneous model
studied here applies when this dependence is absent or can
be eliminated, for example through symmetry assumptions
that allow the dynamics to be described solely by local
match and mismatch states.

Multiple monomers can also be incorporated or removed
in a single reaction. For example, Zhou and coauthors~\cite{zhou2020template} demonstrated the copying of a 16-nucleotide RNA sequence through the successive ligation of four tetranucleotides.
Whitehall and coauthors~\cite{whitehall1994hydrolytic}
observed that cleavage of nascent RNA by yeast RNA
polymerase III occurs predominantly in dinucleotide
increments. 
These observations motivate allowing $b>1$ to
account for the attachment and detachment of
multiple monomers in a single reaction.

In our previous work~\cite{anderson2026mathematical}, we gave a rigorous probabilistic analysis of the memoryless, single-monomer
case ($a=0$, $b=1$). Here, we extend this framework to arbitrary finite sequence memory and block reactions ($a\geq 1$, $b\geq 1$).
Starting directly from the underlying stochastic
dynamics, we establish criteria for positive recurrence,
null recurrence, and transience.
In the transient regime, we prove almost-sure convergence
of the overlapping-block proportions, monomer proportions,
and growth velocity without factorization assumptions.
For $b=1$, our equations recover the partial velocity
equations of Gaspard~\cite[Eq.~(41)]{gaspard2016growth}.
We also provide a probabilistic interpretation of
these quantities in terms of escape probabilities and
establish the existence and uniqueness of a strictly
positive solution in the transient regime.

Our approach uses an overlapping-block representation
to formulate the dynamics as a continuous-time Markov
chain on an infinite rooted tree with finitely many
cone types.
Building on the theory of discrete-time random walks
on trees developed by Woess~\cite{woess2009denumerable},
we extend the analysis to continuous-time
copolymerization processes.
A key difficulty in passing from discrete to continuous
time is that the growth per jump alone does not determine
the growth per unit time.
Since the mean waiting time between successive jumps
depends on the terminal overlapping block, we must also
determine how frequently each such block occurs at the
polymer tip.
This is complicated by detachment events, which expose
previously incorporated monomers whose identities cannot,
in general, be determined from the current terminal block
alone.
Consequently, the sequence of terminal blocks observed
at successive jumps is generally not a Markov chain. We overcome this difficulty by constructing an auxiliary
Markov chain that tracks both the permanently retained
blocks and the occupation counts between successive
last exit times.

The remainder of the paper is organized as follows. Section~\ref{sec:math_model} defines the model and introduces the notation. Section~\ref{sec:example} states the main results and applies them to the persistent copying model of \cite{poulton2019nonequilibrium}, determining its recurrence criteria, limiting composition, and velocity within our framework. Sections~\ref{Criterion for Positive Recurrence, Null Recurrence, and Transience}, \ref{Limiting portion of each type of monomer}, and \ref{Asymptotic Growth Rate} establish the recurrence classification, limiting proportions, and asymptotic growth velocity, respectively. We conclude with a discussion in Section~\ref{Discussion}.

We assume familiarity with Markov chains at the level of \cite{norris1998markov}. For background on Markov chains on trees, we refer to \cite{woess2009denumerable}.

\section{Mathematical model}
\label{sec:math_model} 

In this work, we study a copolymerization model with finite memory and block attachment and detachment, extending the framework introduced in \cite{anderson2026mathematical}. Let
$\M=\{M_1,\dots,M_d\}$ be a finite set of monomer types, with
$d\geq 1$, and fix integers $a,b\geq 1$. A polymer is a finite
sequence of monomers. Each attachment event appends a block
$B\in\M^b$ to the polymer tip, while each detachment event removes the terminal block of $b$ monomers. The reaction rates depend on both the block being attached or detached and the $a$ monomers immediately preceding it.

We take the initial polymer to contain at least $a$ monomers
and assume that this initial sequence cannot detach. Only its
terminal length-$a$ block is needed to determine the rates of
subsequent reactions. We therefore suppress the preceding,
unchanged prefix and denote this terminal block by
$\root\in\M^a$. The state space consists of all polymers obtained
by successively appending blocks of length $b$ to $\root$:
\begin{align*}
    \mT
    =
    \bigcup_{n=0}^{\infty}
    \left\{
        \root B_1\cdots B_n:
        B_1,\dots,B_n\in\M^b
    \right\},
\end{align*}
where $n=0$ corresponds to the root $\root$. The suppressed
prefix can be restored whenever the full polymer length or
composition is needed. We denote the resulting continuous-time
Markov chain by $X$, so that $X(t)\in\mT$ is the polymer at
time $t$.

For any monomer sequence $x$ of length at least $a$, let
$\Phi(x)$ denote its terminal length-$a$ block, henceforth referred to as the \textit{memory block}. In particular,
$\Phi(\root)=\root$. If $\Phi(x)=A$, then attachment of
$B\in\M^b$ changes $x$ to $xB$ at rate $k_{AB}^{+}>0$.
The reverse reaction removes $B$ from $xB$ at rate
$k_{AB}^{-}>0$. Thus, writing $q(x,y)$ for the off-diagonal
transition rates,
\begin{align}
\label{define 11jdksfjiofiasv}
    q(x,xB)=k_{AB}^{+},
    \qquad
    q(xB,x)=k_{AB}^{-},
    \qquad A=\Phi(x).
\end{align}
These rates depend only on $A \in \M^a$ and $B \in \M^b$, independently of the
preceding polymer sequence. No detachment is permitted from
$\root$, and all other off-diagonal transition rates are zero. For example, when $a=b=1$, monomers attach and detach
individually, and the rates depend on the monomer attaching or detaching and the preceding monomer before it. With $\root=M_1$, a polymer $M_1M_2$ can grow to
$M_1M_2M_3$ at rate $k_{M_2M_3}^{+}$, and the reverse
reaction occurs at rate $k_{M_2M_3}^{-}$. More generally,
a monomer $M_j$ attaches to a polymer ending in $M_i$ at
rate $k_{M_iM_j}^{+}$, while $M_j$ detaches from a polymer
ending in $M_iM_j$ at rate $k_{M_iM_j}^{-}$.
The root $M_1$ can gain a monomer but cannot detach any
initial monomer.

To express the finite memory dependence conveniently, we
introduce an \textit{overlapping-block representation} of the polymer.
For a polymer $\root B_1\cdots B_n$, let $A_0=\root$ and
\begin{align*}
    A_j=\Phi(\root B_1\cdots B_j),
    \qquad 1\leq j\leq n-1.
\end{align*}
The polymer then has the unique overlapping length $a+b$ block representation
\begin{align*}
    \root B_1\cdots B_n
    \longleftrightarrow
    (A_0B_1)(A_1B_2)\cdots(A_{n-1}B_n).
\end{align*}
Each block has length $a+b$, and consecutive blocks overlap
in $a$ monomer positions: the last $a$ monomers of one block
are the first $a$ monomers of the next. These shared monomers
are counted only once in the underlying polymer. Equivalently,
the polymer is reconstructed by starting from $\root$ and
appending the last $b$ monomers of each successive block.
The root $\root$ corresponds to the empty block sequence and serves as the initial memory block.

For the example $a=b=1$ and $\root=M_1$, this representation
gives
\begin{align*}
    M_1M_2M_3
    \longleftrightarrow
    (M_1M_2)(M_2M_3).
\end{align*}
The two occurrences of $M_2$ in the block representation refer
to the same monomer in the original polymer.
As a further example, let $a=3$, $b=2$, and
$r=M_1M_2M_3$.
Successively attaching the pairs $M_4M_5$, $M_6M_7$,
and $M_8M_9$ gives
\begin{align*}
    M_1M_2M_3M_4M_5M_6M_7M_8M_9
    \longleftrightarrow
    (M_1M_2M_3M_4M_5)(M_3M_4M_5M_6M_7)(M_5M_6M_7M_8M_9).
\end{align*}
Consecutive blocks overlap in three monomers.
The first block illustrates two useful decompositions:
\begin{align*}
    \underbrace{M_1M_2M_3}_{a}\mid\underbrace{M_4M_5}_{b}
    \quad\text{(detachment)},\qquad
    \underbrace{M_1M_2}_{b}\mid\underbrace{M_3M_4M_5}_{a}
    \quad\text{(attachment)}.
\end{align*}
The first identifies the pair $M_4M_5$ that detaches at rate
$k^-_{M_1M_2M_3M_4M_5}$, while the second identifies the
current memory $\Phi(M_1M_2M_3M_4M_5)=M_3M_4M_5$, so that
$M_6M_7$ attaches at rate $k^+_{M_3M_4M_5M_6M_7}$.

Henceforth, we write elements of $\mT$ in their
overlapping-block representation. If $\Phi(x)=A$, attaching
$B$ appends the block $U=AB$ to this representation; we denote
the resulting state by $x(U)$. Writing
$k_U^{\pm}=k_{AB}^{\pm}$ when $U=AB$, the transition rates become
\begin{align*}
    q(x,x(U))=k_U^{+},
    \qquad
    q(x(U),x)=k_U^{-}.
\end{align*}
At the root, attachment produces the single-block state
$(\root B)$, with rate $k_{\root B}^{+}$.

The total rate out of a state $x$,
\begin{align*}
    q(x):=\sum_{y\neq x}q(x,y),
\end{align*}
is the parameter of its exponential holding time. At the root,
only attachments are possible, so
\begin{align*}
    q(\root)=\sum_{B\in\M^b}k_{\root B}^{+}.
\end{align*}
If a non-root state $x$ has terminal overlapping block
$U\in\M^{a+b}$, then $\Phi(x)=\Phi(U)$ and
\begin{align*}
    q(x)=k_U^{-}+\sum_{B\in\M^b}k_{\Phi(U)B}^{+}.
\end{align*}
Since there are finitely many monomer types and $a,b$ are fixed,
\begin{align*}
    \sup_{x\in\mT}q(x)
    \leq
    \max_{U\in\M^{a+b}}k_U^{-}
    +
    \max_{A\in\M^a}\sum_{B\in\M^b}k_{AB}^{+}
    <\infty.
\end{align*}
The process is therefore non-explosive
\cite{norris1998markov}.

We recall that the graph of a Markov chain is defined in the following manner:
\begin{enumerate}
    \item the vertices of the graph are given by the state space;
    \item the directed edges of the graph, denoted as either $(x,y)$ or $x \to y$, for $x,y\in \mathcal{T}$, are determined by the transitions of the chain;
    \item the labels on the edges are determined by the transition rates (in the case of a continuous-time Markov chain) and by the transition probabilities (in the case of a discrete-time Markov chain).
\end{enumerate}

Note that the process we are considering is a continuous-time Markov chain whose graph is a tree (with root $\root$). (For more on Markov chains on trees, we refer to \cite{woess2009denumerable}.) We will denote the graph of the process by $T$.  For example, in the case of 2 monomers, $M_1$ and $M_2$, $a = 1, b=1$, the process can be visualized via the graph in Figure \ref{fig:2monomerTree}, with growth progressing downward and detachment corresponding to upward edges. Each vertex represents a polymer, expressed in its overlapping-block representation, and directed edges correspond to monomer attachment or detachment at the end of the polymer chain. 

\begin{figure}
    \centering
    \begin{tikzpicture}[
  scale=0.50, transform shape,
  node distance=3cm and 3cm,
  every path/.style={->, >=stealth, thick}]

\node (root) at (0,0) {$\root$};
\node (M1) [below left=of root, xshift=+5mm] {$(\root M_1)$};
\node (M2) [below right=of root, xshift=-5mm] {$(\root M_2)$};
\node (M1M1) [below left=of M1] {$(\root M_1)(M_1M_1)$};
\node (M1M2) [below=of M1] {$(\root M_1)(M_1M_2)$};
\node (M2M1) [below=of M2] {$(\root M_2)(M_2M_1)$};
\node (M2M2) [below right=of M2] {$(\root M_2)(M_2M_2)$};
\node (M1M1M1) [below left=of M1M1, xshift=-9mm] {$(\root M_1)(M_1M_1)(M_1M_1)$};
\node (M1M1M2) [below=of M1M1, xshift=-32mm] {$(\root M_1)(M_1M_1)(M_1M_2)$};
\node (M1M2M1) [below=of M1M2, xshift=-35mm] {$(\root M_1)(M_1M_2)(M_2M_1)$};
\node (M1M2M2) [below=of M1M2, xshift=+8mm] {$(\root M_1)(M_1M_2)(M_2M_2)$};
\node (M2M1M1) [below=of M2M1, xshift=-8mm] {$(\root M_2)(M_2M_1)(M_1M_1)$};
\node (M2M1M2) [below=of M2M1, xshift=+35mm] {$(\root M_2)(M_2M_1)(M_1M_2)$};
\node (M2M2M1) [below=of M2M2, xshift=+32mm] {$(\root M_2)(M_2M_2)(M_2M_1)$};
\node (M2M2M2) [below right=of M2M2, xshift=+9mm] {$(\root M_2)(M_2M_2)(M_2M_2)$};
\node (dots1) [below=1cm of M1M1M1, rotate=90] {...};
\node (dots2) [below=1cm of M1M1M2, rotate=90] {...};
\node (dots3) [below=1cm of M1M2M1, rotate=90] {...};
\node (dots4) [below=1cm of M1M2M2, rotate=90] {...};
\node (dots5) [below=1cm of M2M1M1, rotate=90] {...};
\node (dots6) [below=1cm of M2M1M2, rotate=90] {...};
\node (dots7) [below=1cm of M2M2M1, rotate=90] {...};
\node (dots8) [below=1cm of M2M2M2, rotate=90] {...};
\path (root) edge node[below right] {$k_{\root 1}^+$} (M1);
\path (root) edge node[below left]  {$k_{\root 2}^+$} (M2);
\path (M1) edge node[below right] {$k_{11}^+$} (M1M1);
\path (M1) edge node[below left]  {$k_{12}^+$} (M1M2);
\path (M2) edge node[below right] {$k_{21}^+$} (M2M1);
\path (M2) edge node[below left]  {$k_{22}^+$} (M2M2);
\path (M1M1) edge node[below right] {$k_{11}^+$} (M1M1M1);
\path (M1M1) edge node[left]  {$k_{12}^+$} (M1M1M2);
\path (M1M2) edge node[below right] {$k_{21}^+$} (M1M2M1);
\path (M1M2) edge node[below left]  {$k_{22}^+$} (M1M2M2);
\path (M2M1) edge node[below right] {$k_{11}^+$} (M2M1M1);
\path (M2M1) edge node[below left]  {$k_{12}^+$} (M2M1M2);
\path (M2M2) edge node[right] {$k_{21}^+$} (M2M2M1);
\path (M2M2) edge node[below left]  {$k_{22}^+$} (M2M2M2);
\path (M1) edge[bend left] node[above left] {$k_{\root 1}^-$} (root);
\path (M2) edge[bend right] node[above right] {$k_{\root 2}^-$} (root);
\path (M1M1) edge[bend left] node[above left] {$k_{11}^-$} (M1);
\path (M1M2) edge[bend right] node[right] {$k_{12}^-$} (M1);
\path (M2M1) edge[bend left] node[left]  {$k_{21}^-$} (M2);
\path (M2M2) edge[bend right] node[above right] {$k_{22}^-$} (M2);
\path (M1M1M1) edge[bend left] node[above left] {$k_{11}^-$} (M1M1);
\path (M1M1M2) edge[bend right] node[right] {$k_{12}^-$} (M1M1);
\path (M1M2M1) edge[bend left] node[left] {$k_{21}^-$} (M1M2);
\path (M1M2M2) edge[bend right] node[right] {$k_{22}^-$} (M1M2);
\path (M2M1M1) edge[bend left] node[left] {$k_{11}^-$} (M2M1);
\path (M2M1M2) edge[bend right] node[right] {$k_{12}^-$} (M2M1);
\path (M2M2M1) edge[bend left] node[left] {$k_{21}^-$} (M2M2);
\path (M2M2M2) edge[bend right] node[above right] {$k_{22}^-$} (M2M2);
\end{tikzpicture}
    \caption{Reaction graph, $T$, of the copolymerization process involving two monomer types and $a=b=1$. Each vertex represents a polymer in its overlapping-block representation, and edges represent possible transitions due to monomer block attachment and detachment. We use the abbreviations $k_{ij}^{\pm} = k_{M_i   M_j}^{\pm}$ and $k_{\root i}^{\pm} = k_{\root   M_i}^{\pm}$.}
    \label{fig:2monomerTree}
\end{figure}

Returning to the general case of $d$ monomer types, we write $|x|$ for the number of length-$(a+b)$ blocks in the overlapping-block representation of a polymer $x \in \mT$, with $|\root|=0$. Thus, the number of monomers in $x$ is $L_0+b|x|$, where $L_0$ is the length of the initial polymer. For $x \neq \root$, we define the predecessor $x^{-}$ of $x$ to be the unique neighbor of $x$ that is closer to the root $\root$. In the overlapping-block representation,
$x^-$ is obtained by deleting the last block of $x$,
which corresponds to removing the last $b$ monomers
of the polymer. Consequently,
\begin{align*}
    |x^{-}| = |x| - 1.
\end{align*}
For example, when $a=b=1$ and $r=M_1$, the polymer $x= M_1M_2M_3$ has the overlapping-block representation $(M_1M_2)(M_2M_3)$, so $|x|=2$, while its predecessor is the polymer $M_1M_2$, represented by the single block $ (M_1M_2)$, and hence $|x^{-}| = 1$.

We denote the embedded \textit{discrete-time Markov chain} (DTMC) for the process $X$ via $Z$.  Specifically, let $\tau_n$ denote the $n$th jump time of the process $X$, with $\tau_0$ taken to be zero, then $Z_n = X(\tau_n)$ \cite{norris1998markov}. In this case, the transition probabilities, $\{p(x,y)\}_{x,y\in \mT}$ of $Z$ are given as follows.
\begin{itemize}
    \item For a non-root state $x (B_1 A) \in \mT$, $B_1 \in \M^b$ and $A \in \M^a$, we have
    \begin{align}
    \label{transition matrix P}
        \begin{split}
        p(x (B_1 A) , x (B_1 A)(A B_2)) &= \frac{k_{A   B_2}^+}{k_{B_1 A}^-+ \sum_{B \in \M^b}k_{A   B}^+}, \quad \text{for all }B_2 \in \M^b,  \\
        p(x (B_1 A),x) &= \frac{k_{B_1 A}^-}{k_{B_1 A}^-+ \sum_{B \in \M^b}k_{A   B}^+};
        \end{split}
    \end{align}
    \item For the root $\root$, we have
    \begin{align*}
        p\left(\root, (rB_1)\right)  = \frac{k_{r   B_1}^+}{\sum_{B \in \M^b} k_{r   B}^+}, \quad B_1 \in \M^b.
    \end{align*}
\end{itemize}
Here, $x$ is the predecessor of $x(B_1 A)$, with $x=\root$ permitted. The condition $x (B_1 A) \in \mT$ requires the first $a$ monomers of $B_1 A$ to coincide with $\Phi(x)$. In particular, when $x=\root$, the terminal block must have the form $B_1 A = r B_0$ for some $B_0 \in \M^b$, and the resulting polymer $x(B_1 A)$ is $r B_0$. All other transition probabilities are zero. 

\section{Main results and a worked example}
\label{sec:example}

We investigate the conditions under which the polymer length
tends to infinity and, in this regime, characterize the
limiting composition and asymptotic growth velocity of the
polymer.
In Section~\ref{sec:main-results}, we summarize our main
results in terms of the attachment and detachment rates.
In Section~\ref{sec:persistent-copying}, we apply these
results to a model of persistent polymer copying.

\subsection{Main results}
\label{sec:main-results}

\paragraph{Recurrence criteria.}
The polymer can exhibit three distinct long-term behaviors.
In the transient regime, its length tends to infinity
almost surely.
In the positive recurrent regime, the polymer returns
to its initial state infinitely often with finite expected
return time, and the process admits a stationary
distribution.
In the null recurrent regime, the polymer also returns
to its initial state infinitely often, but the expected
return time is infinite.
Our first question is whether we can determine which
of these three regimes occurs directly from the
reaction rates.

Let $\mathcal{C}=\M^{a+b}$ be the set of overlapping blocks.
Recall that, for $U=AB\in\mathcal{C}$, we write
$k_U^{\pm}=k_{AB}^{\pm}$ and denote the terminal length-$a$
memory block of $U$ by $\Phi(U)$. Define the
$d^{a+b}\times d^{a+b}$ matrix $R$ by
\begin{align*}
    R(U,V)=
    \begin{cases}
        \displaystyle\frac{k_V^{+}}{k_U^{-}},
        & V=\Phi(U)B
          \text{ for some } B\in\M^b,\\[6pt]
        0, & \text{otherwise}.
    \end{cases}
\end{align*}
Each nonzero entry compares the rate of attaching a
compatible next block $V$ with the rate of detaching
the current block $U$. Let $\alpha=\rho(R)$ denote the
spectral radius of $R$. Theorem~\ref{thm:question1} shows
that this single quantity determines the recurrence
classification:
\begin{align*}
    \alpha<1
    &\quad\Longrightarrow\quad
    X \text{ is positive recurrent},\\
    \alpha=1
    &\quad\Longrightarrow\quad
    X \text{ is null recurrent},\\
    \alpha>1
    &\quad\Longrightarrow\quad
    X \text{ is transient}.
\end{align*}

\paragraph{Limiting composition.}
Given that the polymer grows without bound, what fraction of the polymer consists of each monomer type in the long-time limit? This question arises naturally in polymer copying,
where the fraction of incorrectly incorporated
monomers measures the copying error. Let $N_i^X(t)$ denote the number of
monomers of type $M_i$ in the full polymer, including
the fixed initial sequence, and define
\begin{align*}
    \sigma_i(t)
    :=
    \frac{N_i^X(t)}{\sum_{j=1}^d N_j^X(t)}
    =
    \frac{N_i^X(t)}{L_0+b|X(t)|}.
\end{align*}
Thus, $\sigma_i(t)$ is the fraction of monomers of type
$M_i$ at time $t$. To describe the sequence statistics more generally, recall that the overlapping-block representation
introduced in Section~\ref{sec:math_model} corresponds to a sliding window of length $a+b$ that advances $b$ monomers at a time. Thus, consecutive windows overlap in exactly $a$ monomers. For each $U \in \mathcal{C}$, let $\beta_U(x)$ denote the number of occurrences of $U$ in the overlapping-block representation of $x$. We define the empirical proportion of blocks of type $U$ by
\begin{align*}
    \pi_U(t)
    :=
    \frac{\beta_U(X(t))}{|X(t)|},
    \qquad |X(t)|>0.
\end{align*}
When $|X(t)|=0$, we set $\pi_U(t)=0$ for all
$U\in\mathcal{C}$ by convention. In the transient regime, Theorem~\ref{thm:proportion}
establishes that, almost surely, for each $U = AB \in \mathcal{C}$,
\begin{align*}
    \lim_{t\to\infty}\pi_{AB}(t)
    =
    \bar{\pi}_{AB}
    =
    \frac{\ell_A\omega_{AB}m_{\Phi(AB)}}{\ell^\top m}.
\end{align*}
In the overlapping-block representation, the first $a$
monomers $A$ of each block $AB$ provide the sequence memory,
while the remaining $b$ monomers $B$ contribute to
the polymer length.
Consequently,
\begin{align*}
    \lim_{t\to\infty}\sigma_i(t)
    =
    \bar{\sigma}_i
    =
    \frac{1}{b}
    \sum_{A\in\M^a}\sum_{B\in\M^b}
        N_i^B\,\bar{\pi}_{AB},
    \qquad i=1,\dots,d,
\end{align*}
where $N_i^B$ counts the monomers of type $M_i$ in $B$.
These quantities are determined from the reaction rates
as follows. Here $m=(m_A)_{A\in\M^a}$ is the unique strictly positive solution of
\begin{align*}
    m_A
    =
    \sum_{B\in\M^b}
    \frac{k_{AB}^{+}m_{\Phi(AB)}}
         {k_{AB}^{-}+m_{\Phi(AB)}},
    \qquad A\in\M^a.
\end{align*}
We define
\begin{align*}
    \omega_{AB}
    :=
    \frac{k_{AB}^{+}}
         {k_{AB}^{-}+m_{\Phi(AB)}},
    \qquad
    M_{A,A^{\prime}}
    :=
    \sum_{\substack{B\in\M^b\\\Phi(AB)=A^{\prime}}}
        \omega_{AB},
    \quad
     M = \left(M_{A,A^{\prime}} \right)_{A,A^{\prime}}.
\end{align*}
Finally, $\ell=(\ell_A)_{A\in\M^a}$ is a strictly positive
left eigenvector satisfying
\begin{align*}
    \ell^{\top}M=\ell^{\top}.
\end{align*}

\paragraph{Asymptotic growth velocity.}
Knowing that the polymer grows without bound does not tell us how quickly it grows. In particular, does the polymer length grow asymptotically linearly? Can this velocity be determined directly from the attachment and detachment rates?     
Theorem~\ref{thm:velocity} answers these questions in the affirmative. In the transient regime, there exists a deterministic constant $v\in(0,\infty)$ such that
\begin{align*}
    \lim_{t\to\infty}\frac{|X(t)|}{t}
    =
    v
    =
    \frac{\ell^{\top}m}{\ell^{\top}\mathbf{1}},
    \qquad \text{almost surely},
\end{align*}
where $\mathbf{1}$ is the vector of ones indexed by $\M^a$, and $m$ and $\ell$ are the same vectors used to determine the limiting composition. Thus, the growth velocity $v$, measured in blocks per unit time, is a weighted average of the quantities $m_A$, with weights proportional to $\ell_A$. Since each block contributes $b$ monomers, the corresponding growth velocity in monomers per unit time is
\begin{align*}
    \lim_{t\to\infty}\frac{L_0+b|X(t)|}{t}
    =
    bv
    =
    b\,\frac{\ell^{\top}m}{\ell^{\top}\mathbf{1}},
    \qquad \text{almost surely}.
\end{align*}

\subsection{Application to persistent polymer copying}
\label{sec:persistent-copying}

We illustrate our general framework using the model of
persistent copying introduced by Poulton, ten Wolde,
and Ouldridge in~\cite{poulton2019nonequilibrium}.
Using a kinetic approach, the authors derived expressions
for the copying error and growth velocity and identified
the equilibrium threshold. Here, we recover these results within our probabilistic framework and further establish a complete recurrence
classification and almost-sure convergence of the
empirical composition and growth velocity in the
transient regime.
For further discussion of the physical interpretation, we refer the reader to \cite{poulton2019nonequilibrium} and the references therein.

A copy polymer grows along a template, with each incorporated monomer either matching or failing to match the corresponding template position. We denote these possibilities by
\begin{align*}
    A = \text{correct match},
    \qquad
    B = \text{incorrect match}.
\end{align*}
These labels describe the relation between copy and template, rather than chemical species. Symmetry among the monomer species allows the dynamics to be expressed entirely in terms of this match-mismatch sequence. For example, $ABAA$ represents a copy with an incorrect match at its second position and correct matches elsewhere.

The copy separates from the template as it grows: after each completed reaction step, only its terminal monomer remains bound to the template. Attachment breaks the previous terminal contact and forms a new one, while detachment removes the terminal monomer and restores the preceding contact. The reaction rates therefore depend on both the monomer being added or removed and the preceding monomer.

With $\M=\{A, B\}$, this is exactly the $a=b=1$ model considered above. We take the template to be indefinitely extendable and retain the fixed initial segment convention, with its terminal label serving as the root $\root$. The overlapping blocks are $\mathcal{C}=\{A A, A B, B A, B B\}$, and $\Phi(x y)=y$.

Measuring energies in units of $k_B T$, write
\begin{align*}
    \gamma=e^{\Delta G_{\mathrm{K}}}, \qquad \beta=e^{\Delta G_{\mathrm{TT}}}, \qquad \Omega=e^{-\Delta G_{\mathrm{pol}}}.
\end{align*}
Here $\Delta G_{\mathrm{K}}$ controls kinetic discrimination, $\Delta G_{\mathrm{TT}}$ describes the temporary preference for a correct template contact, and $-\Delta G_{\mathrm{pol}}$ is the polymerization free-energy change excluding template interactions. In time units for which the attachment rate of an incorrect monomer is one, the rates are shown in Table \ref{tab:copying-rates}.
\begin{table}[htbp]
    \centering
    \begin{tabular}{|c|c|c|}
    \hline
       Terminal pair $xy$  & $k_{xy}^+$ & $k_{xy}^-$ \\ \hline
       AA & $\gamma$ & $\Omega \gamma$   \\ \hline
       AB & $1$ & $\Omega \beta$   \\ \hline
       BA & $\gamma$ & $\frac{\gamma \Omega}{\beta}$ \\ \hline
       BB & $1$ & $\Omega$ \\ \hline
    \end{tabular}
    \caption{Attachment and detachment rates for the persistent copying model.}
    \label{tab:copying-rates}
\end{table}

\paragraph{The recurrence criteria for the persistent copying model.}

In Theorem \ref{thm:question1}, ordering the overlapping blocks as $A A, A B, B A, B B$, the matrix in our recurrence criterion becomes
\begin{align*}
    R=
    \left(
    \begin{matrix}
        \frac{1}{\Omega} & \frac{1}{\gamma \Omega} & 0 & 0 \\
        0 & 0 & \frac{\gamma}{\beta \Omega} & \frac{1}{\beta \Omega} \\
        \frac{\beta}{\Omega} & \frac{\beta}{\gamma \Omega} & 0 & 0 \\
        0 & 0 & \frac{\gamma}{\Omega} & \frac{1}{\Omega}
    \end{matrix}
    \right).
\end{align*}
The spectral radius of $R$ is $\rho(R) = \frac{2}{\Omega}$. According to Theorem~\ref{thm:question1}, we have
\begin{table}[htbp]
    \centering
    \begin{tabular}{|l|l|l|}
    \hline
         Parameter regime& Spectral radius & Classification  \\ \hline
         $\Delta G_{\mathrm{pol}} < -\log2$ & $\rho(R) < 1$ & Positive recurrent \\ \hline
          $\Delta G_{\mathrm{pol}} = -\log2$ & $\rho(R) = 1$ & Null recurrent \\ \hline
           $\Delta G_{\mathrm{pol}} > -\log2$ & $\rho(R) > 1$ & Transient \\ 
    \hline
    \end{tabular}
    \caption{Recurrence criteria for the copying model.
The threshold is independent of $\Delta G_{\mathrm{K}}$
and $\Delta G_{\mathrm{TT}}$.}
    \label{tab:recurrence}
\end{table}

The phase boundary in the parameter space of
$(\Delta G_{\mathrm{K}}, \Delta G_{\mathrm{pol}},
\Delta G_{\mathrm{TT}})$ is therefore the plane
\begin{align*}
    \Delta G_{\mathrm{pol}} = -\log2.
\end{align*}
This threshold agrees with the equilibrium condition
identified in~\cite{poulton2019nonequilibrium}.
Our recurrence classification further shows that the
process is null recurrent at this threshold.
In particular, the polymer returns to its initial state
infinitely often almost surely, but the expected return
time is infinite.
In the transient regime, the length of the polymer
tends to infinity almost surely.

\paragraph{Limiting composition.}
We now assume the transient regime, $\Delta G_{\mathrm{pol}} > -\log 2$, or equivalently $0<\Omega<$ 2. Substituting the rates into the general equations for $m$ gives the strictly positive solution $m=\left(m_A, m_B\right)^{\top}$ of
\begin{align}
\label{eq:copying-m}
\begin{split}
    & m_A = \frac{\gamma m_A}{\Omega \gamma +m_A} +\frac{m_B}{\Omega \beta +m_B}, \\
    & m_B = \frac{\gamma m_A}{\frac{\Omega \gamma}{\beta} +m_A} +\frac{m_B}{\Omega +m_B}.
\end{split}
\end{align}

Since $a=b=1$, we have $\Phi(xy)=y$ for $x,y\in\{A,B\}$.
Thus,
\begin{align*}
    \omega_{xy}=\frac{k_{xy}^{+}}{k_{xy}^{-}+m_y}.
\end{align*}
Substituting the reaction rates yields the matrix
\begin{align*}
    M=
    \left(
\begin{array}{cc}
   \omega_{AA}  &  \omega_{AB}\\
    \omega_{BA} & \omega_{BB}
\end{array}
    \right)
    =
    \left(
\begin{array}{cc}
    \frac{\gamma} {\Omega \gamma + m_A} &  \frac{1}{\Omega \beta + m_B} \\
    \frac{\gamma}{\Omega \frac{\gamma}{\beta} + m_A} & \frac{1}{\Omega + m_B} 
\end{array}
    \right)
\end{align*}
and $Mm = m$. A positive left eigenvector of $M$ corresponding to the eigenvalue $1$ is given by
\begin{align*}
    \ell^{\top} = \left(\begin{array}{cc}
        \omega_{BA} & 1-\omega_{AA} 
    \end{array}\right).
\end{align*}
Since $a=b=1$, the overlapping blocks are simply adjacent
pairs of monomers, counted by moving a window of length
$2$ along the polymer one monomer at a time.
For example, the sequence $\mathrm{AABABB}$, with the
first $A$ serving as the root $\root$, contains
the five adjacent pairs $\mathrm{AA}$, $\mathrm{AB}$,
$\mathrm{BA}$, $\mathrm{AB}$, and $\mathrm{BB}$, giving
an empirical proportion of $2/5$ for $\mathrm{AB}$.
Thus, $\bar{\pi}_{xy}$ is the limiting fraction of
adjacent pairs of type $xy$, for $x,y\in\{A,B\}$.
The general formula for the limiting block proportions
reduces to
\begin{align*}
    \bar{\pi}_{AA} & = \frac{\omega_{AA} (1-\omega_{BB})}{2-\omega_{AA}-\omega_{BB}}, \\
    \bar{\pi}_{AB} & =\bar{\pi}_{BA} = \frac{ (1-\omega_{AA}) (1-\omega_{BB})}{2-\omega_{AA}-\omega_{BB}}, \\
    \bar{\pi}_{BB} & = \frac{\omega_{BB} (1-\omega_{AA})}{2-\omega_{AA}-\omega_{BB}}. 
\end{align*}
Since $b=1$, the monomer proportions follow by summing over the preceding label. Thus, Theorem~\ref{thm:proportion} gives, almost surely,
\begin{align}
    \label{eq:copying-composition}
    \begin{split}
        \lim_{t\to\infty}\sigma_A(t)
        =
        \bar{\sigma}_A = \bar{\pi}_{AA}  + \bar{\pi}_{BA} 
        &=
        \frac{1-\omega_{BB}}
             {2-\omega_{AA}-\omega_{BB}} = \frac{1-\frac{1}{\Omega+m_B}}{2-\frac{\gamma}{\Omega \gamma + m_A}-\frac{1}{\Omega + m_B}}  ,\\
        \lim_{t\to\infty}\sigma_B(t)
        =
        \bar{\sigma}_B = \bar{\pi}_{AB}  + \bar{\pi}_{BB} 
        &=
        \frac{1-\omega_{AA}}
             {2-\omega_{AA}-\omega_{BB}} = \frac{1-\frac{\gamma}{\Omega \gamma + m_A}}{2-\frac{\gamma}{\Omega \gamma + m_A}-\frac{1}{\Omega + m_B}} .
    \end{split}
\end{align}
In particular, $\bar{\sigma}_B$ is the limiting error fraction in the copy.

\paragraph{Growth velocity.}
Theorem~\ref{thm:velocity} gives
\begin{align}
    \label{eq:copying-velocity}
    v = \frac{\frac{\gamma m_A}{ \frac{\Omega \gamma}{\beta}+ m_A} + \left(1-\frac{\gamma}{\Omega \gamma + m_A}\right) m_B}{\frac{\gamma}{\frac{\Omega \gamma}{\beta}+ m_A} + 1 -\frac{\gamma}{\Omega \gamma + m_A}},
\end{align}
Because each attachment adds one monomer, the block and monomer velocities coincide:
\begin{align*}
    \lim _{t \to \infty} \frac{|X(t)|}{t}=\lim _{t \to \infty} \frac{L_0+|X(t)|}{t}=v, \quad \text { almost surely } .
\end{align*}
Solving the two equations in \eqref{eq:copying-m} therefore determines both the error fraction and the growth velocity for any parameters in the transient regime.

\section{Criterion for positive recurrence, null recurrence, and transience}
\label{Criterion for Positive Recurrence, Null Recurrence, and Transience}

In this section, we will determine the recurrence properties of the CTMC $X$. Specifically, we will prove the following theorem.
\begin{theorem}
\label{thm:question1}
Let $\mathcal{C} = \M^{a+b}$. For $U=AB \in \mathcal{C}$, where $A \in \M^a$ and $B \in \M^b$, write $k_U^{\pm} = k_{AB}^{\pm}$ and let $\Phi(U)$ denote the terminal length-$a$ memory block of $U$. Define the $d^{a+b} \times  d^{a+b}$ matrix $R$ by
\begin{align}
    \label{R matrix definition}
    R(U,V) : =
    \begin{cases}
    \frac{k_V^+}{k_U^-}, & V= \Phi(U) B \text{ for some } B \in \M^b, \\
    0, &\text{ otherwise,}
    \end{cases}
\end{align}
and let $\alpha=\rho(R)$ denote its spectral radius. If $\alpha < 1$, then the process $X$ is positive recurrent. If $\alpha = 1$, then $X$ is null recurrent.  If $\alpha > 1$,  then $X$ is transient.
\end{theorem}

To prove Theorem~\ref{thm:question1}, we apply the recurrence
classification for random walks on trees with finitely
many cone types established in
\cite[Theorem~9.78]{woess2009denumerable}
to the embedded DTMC $Z$.
Since the total jump rates of $X$ are uniformly bounded
above and bounded away from zero, the CTMC $X$ and its
embedded chain $Z$ have the same recurrence classification.

The plan for the proof of Theorem \ref{thm:question1} is to leverage a particular symmetry of the process.  Specifically, states with the same terminal overlapping block have identical transition structure in their subtrees, including the transition to their respective predecessors. We formalize this symmetry through ``cone types,'' one for each terminal overlapping block. We will then define a matrix $R$ associated with the
various cone types, whose spectral radius determines
the recurrence classification of the process.

The following two definitions are adapted from
\cite[Definition~9.74]{woess2009denumerable},
with the additional requirement that each subtree
root be labeled by its terminal overlapping block.
\begin{definition}
\label{cone}
For $x \in \mT\setminus \{\root\}$, we define
\begin{align*}
\mT_x &= \{z \in \mT : |z| \geq  |x| \text{ and the first } |x| \text{ overlapping blocks of } z \text{ coincide with those of } x\},
\end{align*}
and $\overline \mT_x = \mT_x \cup\{x^-\}$.
We  define $T_x$ to be the graph with vertices $\overline \mT_x$ and directed edges 
\begin{align*}
     \{y\to z: y\to z \text{ is an edge of } \ T \text{ and } y \in \mT_x\},
\end{align*}
which are precisely the edges with ``starting'' polymer contained within $\mT_x$ (so that $x\to x^-$ is included but $x^-\to x$ is not).  Finally, the labels for the edges of the graph $T_x$ are inherited from $T$.  That is, the label for $y \to z$ in $T_x$ is the same as the label for $y\to z$ in $T$. In addition, we label the root $x$ of $T_x$ by
its terminal overlapping block.
\end{definition}

Note that $T_x$ can be viewed as a subtree rooted at $x$, containing all extensions obtained by successively appending admissible overlapping blocks.  For technical reasons, it also includes the predecessor state $x^-$ and the transition from $x$ to $x^-$.
\begin{definition}
\label{cone type}
Two subtrees $T_x$ and $T_y$ are isomorphic if there
is a root-preserving bijection between their underlying
graphs that preserves edges, edge labels, and root labels.
We term the isomorphism classes \emph{cone types} and, for
$x\neq\root$, denote the cone type of $T_x$ by $C(x)$.
The inclusion of root labels ensures that distinct
terminal overlapping blocks correspond to distinct
cone types, even when the corresponding reaction
rates are identical.
\end{definition}

The additional root labels may distinguish otherwise
isomorphic subtrees. Thus, our classification of cone
types is a refinement of that in
\cite[Definition~9.74]{woess2009denumerable}.
We retain this finer classification throughout the
paper. As we show below, this refinement does not
affect the application of the recurrence criterion
in \cite[Theorem~9.78]{woess2009denumerable}.

By Definitions \ref{cone} and \ref{cone type}, for each
monomer block $U\in\M^{a+b}$, the subtrees rooted at
admissible states of the form $x(U)$ share the same
cone type, which we denote by $C_U$.
Let $I:=\{C_U:U\in\M^{a+b}\}$.
We define $C:\mT\to I\cup\{C_0\}$ by
$C(x(U))=C_U$ for every admissible state $x(U)$ and,
for convenience, $C(\root)=C_0$, where $C_0\notin I$
is not considered a cone type.
Throughout, we identify each cone type $C_U$ with its
corresponding terminal overlapping block $U$.
When referring to the ``cone type of $x$'', we always
mean the cone type of the associated subtree $T_x$.

For a visual example, we again return to the case of two monomer types with $a=b=1$. The four possible terminal monomer blocks are $M_1M_1, M_1M_2, M_2M_1, M_2M_2$. See Figure~\ref{fig:cone type tree} for a version of Figure~\ref{fig:2monomerTree}, but with representative subtrees of cone type $C_{M_1M_1}$, $C_{M_1M_2}$, $C_{M_2M_1}$, $C_{M_2M_2}$ colored blue, red, purple, and green, respectively. There are, in fact, infinitely many subtrees of each cone type, and each such subtree is infinite, but only one for each cone type is shown in the figure for visual clarity.

\begin{figure}
    \centering
    \begin{tikzpicture}[
  scale=0.50, transform shape,
  node distance=3cm and 3cm,
  every path/.style={->, >=stealth, thick}]

\node (root) at (0,0) {$\root$};
\node (M1) [below left=of root, xshift=+5mm] {$(\root M_1)$};
\node (M2) [below right=of root, xshift=-5mm] {$(\root M_2)$};
\node (M1M1) [below left=of M1] {$\textcolor{blue}{(\root M_1)(M_1M_1)}$};
\node (M1M2) [below=of M1] {$\textcolor{red}{(\root M_1)(M_1M_2)}$};
\node (M2M1) [below=of M2] {$\textcolor{purple}{(\root M_2)(M_2M_1)}$};
\node (M2M2) [below right=of M2] {$\textcolor{green}{{(\root M_2)(M_2M_2)}}$};
\node (M1M1M1) [below left=of M1M1, xshift=-9mm] {$\textcolor{blue}{(\root M_1)(M_1M_1)(M_1M_1)}$};
\node (M1M1M2) [below=of M1M1, xshift=-32mm] {$\textcolor{blue}{(\root M_1)(M_1M_1)(M_1M_2)}$};
\node (M1M2M1) [below=of M1M2, xshift=-35mm] {$\textcolor{red}{(\root M_1)(M_1M_2)(M_2M_1)}$};
\node (M1M2M2) [below=of M1M2, xshift=+8mm] {$\textcolor{red}{(\root M_1)(M_1M_2)(M_2M_2)}$};
\node (M2M1M1) [below=of M2M1, xshift=-8mm] {$\textcolor{purple}{(\root M_2)(M_2M_1)(M_1M_1)}$};
\node (M2M1M2) [below=of M2M1, xshift=+35mm] {$\textcolor{purple}{(\root M_2)(M_2M_1)(M_1M_2)}$};
\node (M2M2M1) [below=of M2M2, xshift=+32mm] {$\textcolor{green}{(\root M_2)(M_2M_2)(M_2M_1)}$};
\node (M2M2M2) [below right=of M2M2, xshift=+9mm] {$\textcolor{green}{(\root M_2)(M_2M_2)(M_2M_2)}$};
\node (dots1) [below=1cm of M1M1M1, rotate=90, text=blue] {...};
\node (dots2) [below=1cm of M1M1M2, rotate=90, text=blue] {...};
\node (dots3) [below=1cm of M1M2M1, rotate=90, text=red] {...};
\node (dots4) [below=1cm of M1M2M2, rotate=90, text=red] {...};
\node (dots5) [below=1cm of M2M1M1, rotate=90, text=purple] {...};
\node (dots6) [below=1cm of M2M1M2, rotate=90, text=purple] {...};
\node (dots7) [below=1cm of M2M2M1, rotate=90, text=green] {...};
\node (dots8) [below=1cm of M2M2M2, rotate=90, text=green] {...};
\path (root) edge node[below right] {$k_{\root 1}^+$} (M1);
\path (root) edge node[below left]  {$k_{\root 2}^+$} (M2);
\path (M1) edge node[below right] {$k_{11}^+$} (M1M1);
\path (M1) edge node[below left]  {$k_{12}^+$} (M1M2);
\path (M2) edge node[below right] {$k_{21}^+$} (M2M1);
\path (M2) edge node[below left]  {$k_{22}^+$} (M2M2);
\path (M1M1) edge[draw=blue] node[below right, text=blue] {$k_{11}^+$} (M1M1M1);
\path (M1M1) edge[draw=blue] node[left, text=blue]  {$k_{12}^+$} (M1M1M2);
\path (M1M2) edge[draw=red] node[below right, text=red] {$k_{21}^+$} (M1M2M1);
\path (M1M2) edge[draw=red] node[below left, text=red]  {$k_{22}^+$} (M1M2M2);
\path (M2M1) edge[draw=purple] node[below right, text=purple] {$k_{11}^+$} (M2M1M1);
\path (M2M1) edge[draw=purple] node[below left, text=purple]  {$k_{12}^+$} (M2M1M2);
\path (M2M2) edge[draw=green] node[right, text=green] {$k_{21}^+$} (M2M2M1);
\path (M2M2) edge[draw=green] node[below left, text=green]  {$k_{22}^+$} (M2M2M2);
\path (M1) edge[bend left] node[above left] {$k_{\root 1}^-$} (root);
\path (M2) edge[bend right] node[above right] {$k_{\root 2}^-$} (root);
\path (M1M1) edge[bend left, draw=blue] node[above left, text=blue] {$k_{11}^-$} (M1);
\path (M1M2) edge[bend right, draw=red] node[right,text=red] {$k_{12}^-$} (M1);
\path (M2M1) edge[bend left, draw=purple] node[left,text=purple]  {$k_{21}^-$} (M2);
\path (M2M2) edge[bend right, draw=green] node[above right, text=green] {$k_{22}^-$} (M2);
\path (M1M1M1) edge[bend left, draw=blue] node[above left, text=blue] {$k_{11}^-$} (M1M1);
\path (M1M1M2) edge[bend right, draw=blue] node[right, text=blue] {$k_{12}^-$} (M1M1);
\path (M1M2M1) edge[bend left, draw=red] node[left, text=red] {$k_{21}^-$} (M1M2);
\path (M1M2M2) edge[bend right, draw=red] node[right, text=red] {$k_{22}^-$} (M1M2);
\path (M2M1M1) edge[bend left, draw=purple] node[left, text=purple] {$k_{11}^-$} (M2M1);
\path (M2M1M2) edge[bend right, draw=purple] node[right, text=purple] {$k_{12}^-$} (M2M1);
\path (M2M2M1) edge[bend left, draw=green] node[left, text=green] {$k_{21}^-$} (M2M2);
\path (M2M2M2) edge[bend right, draw=green] node[above right, text=green] {$k_{22}^-$} (M2M2);

\end{tikzpicture}
    \caption{Reaction graph, $T$, of the copolymerization process involving two monomer types and $a=b=1$. Each vertex represents a polymer in its overlapping-block representation, and edges represent possible transitions due to monomer block attachment and detachment. We use the abbreviations $k_{ij}^{\pm} = k_{M_i   M_j}^{\pm}$ and $k_{ri}^{\pm} = k_{r   M_i}^{\pm}$.}
    \label{fig:cone type tree}
\end{figure}

We prove the main theorem of this section as follows.

\begin{proof}[Proof of Theorem \ref{thm:question1}]
Let $\mathcal{C}=\M^{a+b}$. For $U=AB \in \mathcal{C}$, where $A \in \M^{a}$ and $B \in \M^{b}$, write $k_U^{\pm} = k_{A   B}^{\pm}$. Recall that $\Phi(U)$ denotes the terminal length-$a$ memory block of $U$. We define a matrix $R$, indexed by the blocks in $\M^{a+b}$, whose spectral radius $\alpha=\rho(R)$ will determine whether the process is transient or recurrent. Specifically, for $U \in \M^{a+b}$ and $B_1 \in \M^b$,
\begin{align*}
    &a(U, \Phi(U)B_1) = \frac{k_{\Phi(U)   B_1}^+}{k_U^- + \sum_{B \in \M^b} k_{\Phi(U)   B}^+},\quad \text{and} \quad 
    a(U^-)=\frac{k_U^-}{k_U^- +\sum_{B \in \M^b} k_{\Phi(U)   B}^+},
\end{align*}
where $a(U,\Phi(U)B_1)$ is the transition probability from a state $x(U)$ to $x(U)(\Phi(U)B_1)$, and $a(U^-)$ is the probability of moving from $x(U)$ to $x$ (compare with \eqref{transition matrix P}). Following the construction in
\cite[(9.77)]{woess2009denumerable}, we define
\begin{align*}
    R_{U, \Phi(U)B_1} = \frac{a(U, \Phi(U)B_1)}{a(U^{-})} = \frac{k_{\Phi(U)   B_1}^+}{k_U^-}, \quad B_1 \in \M^b,
\end{align*}
with all other entries equal to zero.

Recall that the additional root labels may distinguish
cone types that would otherwise be identical under
the original classification in \cite{woess2009denumerable}.
For each row of $R$, summing the
entries over all refined cone types corresponding
to the same original cone type recovers the
corresponding entry of the matrix defined
in~\cite[(9.77)]{woess2009denumerable}.
Since any terminal overlapping block can be reached
from any other by successive attachments, both
matrices are irreducible.
Consequently, a strictly positive right eigenvector
of the original matrix corresponding to its spectral
radius induces a strictly positive right eigenvector
of $R$ with the same eigenvalue by assigning the
same component to all refinements of each original
cone type. Hence, by the Perron--Frobenius theorem,
the two matrices have the same spectral radius.

By \cite[Theorem~9.78]{woess2009denumerable},
the embedded chain $Z$ is positive recurrent,
null recurrent, or transient according as
$\alpha<1$, $\alpha=1$, or $\alpha>1$, respectively.

Since there are finitely many terminal overlapping blocks
and all reaction rates are strictly positive, there exist
constants $q_{\min}$ and $q_{\max}$ such that
\begin{align*}
    0<q_{\min}\leq q(x)\leq q_{\max}<\infty,
    \qquad x\in\mT.
\end{align*}
In particular, $X$ is non-explosive.
By \cite[Theorem~3.4.1]{norris1998markov},
$X$ is recurrent if and only if $Z$ is recurrent.

Moreover, by \cite[Theorem~3.5.1]{norris1998markov},
a measure $\mu$ is invariant for $X$ if and only if
the measure $\nu(x)=q(x)\mu(x)$ is invariant for $Z$.
Since
\begin{align*}
     q_{\min}\sum_{x\in\mT}\mu(x)
    \leq \sum_{x\in\mT}\nu(x)
    \leq q_{\max}\sum_{x\in\mT}\mu(x),
\end{align*}
$\mu$ has finite total mass if and only if $\nu$ does.
Thus, $X$ admits an invariant probability distribution
if and only if $Z$ does.
By \cite[Theorems~1.7.7 and~3.5.3]{norris1998markov},
this implies that $X$ is positive recurrent if and only
if $Z$ is positive recurrent.
Consequently, $X$ and $Z$ have the same recurrence
classification.
This completes the proof.
\end{proof}

\begin{remark}
In the positive recurrent regime, the stationary
distribution of $X$ admits an explicit product form.
Specifically,
\begin{align}
    \mu(x)
    =
    \mu(\root)
    \prod_{U\in\mathcal{C}}
    \left(\frac{k_U^+}{k_U^-}\right)^{\beta_U(x)},
    \qquad x\in\mT,
    \label{eq:stationary-distribution}
\end{align}
where $\beta_U(x)$ denotes the number of occurrences
of $U$ in the overlapping-block representation of $x$
and $\mu(\root)$ is the normalizing constant.
Indeed, for each admissible transition from $x$ to $x(U)$,
\begin{align*}
    \mu(x)k_U^+=\mu(x(U))k_U^-,
\end{align*}
so that the detailed balance equations hold.
Since $X$ is irreducible and positive recurrent,
this reversible measure can be normalized to obtain
the unique stationary distribution.
\end{remark}

\section{Limiting proportion of each monomer type}
\label{Limiting portion of each type of monomer}

We now turn to our second question. Throughout this section, we assume that $\alpha = \rho(R) > 1$,
so that the process $X$ is transient and $\lim_{t \to \infty} \left|X_t\right| = \infty$, almost surely \cite[Theorem 9.18]{woess2009denumerable}. For each $i \in \{1,\dots,d\}$ and any $t \ge 0$, we denote the number of occurrences of the monomer $M_i$ in the polymer $X(t)$ by $N_i^X(t)$. Since $|X(t)|$ counts overlapping blocks, the total number of monomers is $L_0+b|X(t)|$. The proportion of monomer $M_i$ at time $t$ is then
\begin{align}
\label{eq:98769877689}
    \sigma_i(t) :=\frac{N_i^X(t)}{\sum_{j=1}^d N_j^X(t)}= \frac{N_i^X(t)}{L_0+b|X(t)|},
\end{align}
When $X(t)=\root$, we have $ \sigma_i(t) = \frac{N_i^{\text{seed}}}{L_0}$, where $N_i^{\text{seed}}$ denotes the number of monomers of type $M_i$ in the initial polymer. Recall that $\beta_U(x)$ denotes the number of occurrences
of $U$ in the overlapping-block representation of $x$.
For $|X(t)|>0$, the empirical block proportions are given by
\begin{align*}
    \pi_U(t)=\frac{\beta_U(X(t))}{|X(t)|},
    \qquad U\in\mathcal{C}.
\end{align*}
When $|X(t)|=0$, we set $\pi_U(t)=0$ for all
$U\in\mathcal{C}$ by convention.

In this section, we prove the following. 
\begin{theorem}
    \label{thm:proportion}
In the transient regime, i.e., when $\alpha>1$, for each
$i\in\{1,\ldots,d\}$, we have
\begin{align*}
    \lim_{t\to\infty}\sigma_i(t)
    =\bar{\sigma}_i
    =\frac{1}{b}
    \sum_{A\in \M^a}
    \sum_{B\in \M^b}
    N_i^B\bar{\pi}_{AB},
\end{align*}
almost surely, where $N_i^B$ is the number of monomers
of type $M_i$ in $B$. Moreover, for each
$AB\in\mathcal{C}$, almost surely,
\begin{align}
    \label{eq:limiting-block-proportions}
    \lim_{t\to\infty}\pi_{AB}(t)
    =\bar{\pi}_{AB}
    =\frac{\ell_A\omega_{AB}m_{\Phi(AB)}}{\ell^\top m}.
\end{align}
These quantities are determined from the reaction rates
as follows. Let $m=(m_A)_{A\in\M^a}$ be the unique strictly positive
solution (column vector) of
\begin{align}
    \label{eq:main-results-m}
    m_A
    =
    \sum_{B\in\M^b}
    \frac{k_{AB}^{+}m_{\Phi(AB)}}
         {k_{AB}^{-}+m_{\Phi(AB)}},
    \qquad A\in\M^a,
\end{align}
and define
\begin{align}
    \label{eq:main-results-omega}
    \omega_{AB}
    :=
    \frac{k_{AB}^{+}}
         {k_{AB}^{-}+m_{\Phi(AB)}},
    \qquad
    M_{A,A^{\prime}}
    :=
    \sum_{\substack{B\in\M^b\\\Phi(AB)=A^{\prime}}}
        \omega_{AB}, 
    \qquad
    M = \left(M_{A,A^{\prime}} \right)_{A,A^{\prime}}.
\end{align}
Finally, $\ell=(\ell_A)_{A\in\M^a}$ is a strictly positive
left eigenvector (column vector) satisfying
\begin{align}
    \label{eq:main-results-ell}
    \ell^{\top}M=\ell^{\top}.
\end{align}
\end{theorem}

Our proof builds on the theory of discrete-time random
walks on trees developed by Woess~\cite{woess2009denumerable},
who established the Markov property of the boundary
process and characterized its transition probabilities
in terms of hitting probabilities.
We extend this framework to continuous-time
copolymerization processes with finite sequence memory
and block attachment and detachment.
In particular, we characterize the relevant hitting
probabilities in terms of the reaction rates and
establish the existence and uniqueness of a strictly
positive solution to the nonlinear system
\eqref{eq:main-results-m} for $m$.
We then derive an explicit formula for the stationary
distribution of the associated cone-type Markov chain and
establish almost-sure convergence of the block and
monomer proportions in the original continuous-time
process $X$.

To prove the theorem, it suffices to study the embedded discrete-time Markov chain $\{Z_n\}_{n \ge 0}$. Recall that the process starts at the root $\root$, so that $Z_0=\root$ almost surely.
We begin by defining some of the key objects for the next two sections.  First, 
we define the $k$th \textit{level} of the graph $T$ to be the subset of the state space $\mT$ consisting of polymers with $k$ overlapping representation blocks. Next, the random times $\{e_k\}_{k \ge 0}$ are defined to be the \textit{last} time the process $Z$ visits level $k$.  That is,
\begin{align*}
    e_k = \sup \left\{ n \geq 0 : \left|Z_n\right| = k \right\}.
\end{align*}
Note that because the process is assumed to be transient, we have $e_k < \infty$ for each $k$, with probability one, and that for any $k \geq 0$, we have $|Z_{e_k}| = k$ and $|Z_n| > k$ for all $n > e_k$. Note also that the $e_k$ are \textit{not} stopping times.

We now construct the process $\{W_k\}_{k \geq 0}$, sometimes
referred to as the \textit{boundary process}~\cite{woess2009denumerable}. For each $k\geq0$, we set
\begin{align*}
    W_k = Z_{e_k},
\end{align*}
which records the state visited by $Z$ at its last visit
to level $k$.

The key observation is that the first $k$ overlapping
blocks of the polymer remain unchanged after time $e_k$.
Indeed, since attachment and detachment occur only at the
polymer tip, removing any of these blocks would require
the process to return to the level $k-1$, which is
impossible after $e_k$. Thus, $W_k$ records the first $k$ blocks that are permanently retained in the growing polymer. As $k$ increases, the boundary process reveals the limiting polymer sequence one block at a time.

This observation motivates our proof strategy. 
By Theorem~\ref{thm:WisMC}, the boundary process is itself a Markov chain. We will show that the associated sequence of cone
types $\{C(W_k)\}_{k\geq1}$ forms an irreducible Markov
chain on the finite state space $\mathcal{C}$.
Its stationary distribution therefore determines the
limiting frequencies of overlapping blocks along the
boundary process.

We begin by characterizing the transition probabilities
of the boundary process $\{W_k\}_{k\ge 0}$. To that end, for any $x, y \in \mT$, define $ f^{(0)}(x,y) = 0$ and for $n \ge 1$,
\begin{align*}
    f^{(n)}(x,y) = P_x \left( Z_n = y, \ Z_m \neq y \text{ for } 0 < m < n \right),
\end{align*}
which is the probability that the first time the process $Z$ enters state $y$ is at time $n$ (after $n$ jumps), given that the process $Z$ starts at state $x$.  We then define
\begin{align}
\begin{split}
    F(x,y)  &:= \sum_{n=0}^\infty f^{(n)}(x,y)= P_x(\text{the process enters state } y \text{ in finite time}).
\end{split}
\label{Sec4:F}
\end{align}

It is intuitively clear that the value $F(x (U), x)$ only depends on the cone type $C(x (U))= C_U$ for an admissible state $x(U)$.  
(For a reference to this fact, see Chapter 9, page 276 in \cite{woess2009denumerable}.) 
Hence, we denote for an admissible state $x(U)$,
\begin{align}
\label{eq:F_i_sec4}
    F_U := F(x (U), x).
\end{align}
Note that each $F_U$ is strictly greater than zero and is also strictly less than one \cite[Lemma 9.98]{woess2009denumerable}.

We now state the following key result from \cite{woess2009denumerable}.

\begin{theorem}
\label{thm:WisMC}
  In the transient case, i.e., $\alpha > 1$,  the process $\left\{W_k\right\}_{k \geq 1}$ is  a Markov chain. For $k \geq 2 $, $x \in \mT$ with $|x| = k-1$ and any $y \in \mT$ for which $x=y^-$, we have the following transition probabilities
  \begin{align*}
      P\left(W_k = y \mid W_{k-1} = x\right) = F(x, x^{-}) \cdot \frac{1 - F(y, x)}{1 - F(x, x^{-})} \cdot \frac{p(x, y)}{p(x, x^{-})},
  \end{align*}
  where the $p$ are given in and around \eqref{transition matrix P}.
\end{theorem}

From this, we can immediately calculate the transition probabilities for $W_k$ in terms of $F$. In particular, for admissible polymer $x (B_1 A)$ with $|x (B_1 A)|=k$, where $B_1 \in \M^b$ and $A \in \M^a$, and any $B_2 \in \M^b$, the theorem gives
\begin{align*}
P\left(W_{k+1} = x \left(B_1 A\right) \left(A B_2\right) \mid W_k = x \left(B_1 A\right)  \right)
&= F_{B_1 A} \cdot \frac{1 - F_{A B_2}}{1 - F_{B_1 A}} \cdot \frac{p\left(x \left(B_1 A\right), x \left(B_1 A\right) \left(A B_2\right)\right)}{p(x \left(B_1 A\right), x)} \notag\\
&= F_{B_1 A} \cdot \frac{1 - F_{A B_2}}{1 - F_{B_1 A}} \cdot \frac{\frac{k_{A B_2}^{+}}{k_{B_1 A}^{-} +\sum_{B \in \M^b} k_{A B}^{+} }}{\frac{k_{B_1 A}^{-}}{ k_{B_1 A}^{-} + \sum_{B \in \M^b} k_{A B}^{+} }} \notag\\
&= F_{B_1 A} \cdot \frac{1 - F_{A B_2}}{1 - F_{B_1 A}} \cdot \frac{k_{A B_2}^{+}}{k_{B_1 A}^{-}}.
\end{align*}
Note that each term is well defined because $F <1$  and that each term is also strictly positive.  
We then immediately conclude that the process $\{ C(W_k) \}_{k \ge 1}$ is irreducible and has the following transition probabilities
\begin{align*}
    P\left(C(W_{k+1}) = C_{A B_2} \mid C(W_k) = C_{B_1 A}\right) =F_{B_1 A} \cdot \frac{1 - F_{A B_2}}{1 - F_{B_1 A}} \cdot \frac{k_{A B_2}^{+}}{k_{B_1 A}^{-}}.
\end{align*}
We can now give a $d^{a+b} \times d^{a+b}$ transition matrix $\mathcal{V}$ for the Markov chain $\{ C(W_k) \}_{k \ge 1}$: 
\begin{align}
\label{general_M_matrix}
\begin{split}
\mathcal{V}_{B_1A,AB_2} :=  P(C(W_{k+1})=  C_{A B_2} \mid  C(W_k)  = C_{B_1 A}) 
= F_{B_1 A} \cdot \frac{1 - F_{A B_2}}{1 - F_{B_1 A}} \cdot \frac{k_{A B_2}^{+}}{k_{B_1 A}^{-}} >0.
\end{split}
\end{align}
This matrix $\mathcal{V}$ indicates $\{ C(W_k) \}_{k \ge 1}$ is irreducible and positive recurrent (under our transient assumption). It therefore admits a unique stationary distribution $\bar{\pi} = (\bar{\pi}_U)_{U \in \mathcal{C}}$ of this Markov chain  $\{ C(W_k) \}_{k \ge 1}$. Then $\bar{\pi}$ satisfies:
\begin{align}
    \bar{\pi} \mathcal{V} = \bar{\pi}, \quad \sum_{U \in \mathcal{C}} \bar{\pi}_U = 1.
    \label{stationary_general}
\end{align}

We now establish several propositions to derive the stationary distribution for the process under \eqref{stationary_general}.
\begin{proposition}
\label{proposition 434343}
    The vector $(F_U)_{U \in \mathcal{C}}$ is the minimal
nonnegative solution of the following system of
equations,
    \begin{align}
    \label{Properties of F d-types}
        &F_{B_1 A} = \frac{ k_{B_1 A}^{-} + \sum_{B \in \M^b} k_{A B}^{+}  F_{A B}F_{B_1 A} }{k_{B_1 A}^{-} +\sum_{B \in \M^b} k_{A B}^{+}}, \quad B_1 \in \M^b, \quad A \in \M^a.
    \end{align}
\end{proposition}

\begin{proof}
    The proof of the above proposition can be found in and around \cite[Equation 9.76]{woess2009denumerable}.
\end{proof}

\begin{proposition}
    \label{proposition calculation oewfhdk}
    For each memory block $A \in \M^a$, we define
    \begin{align}
    \label{define mA}
    m_A:= \sum_{B \in \M^b} k_{A B}^{+} \left(1 - F_{AB} \right).
    \end{align}
Then $m=(m_A)_{A\in\M^a}$ is the unique strictly positive
solution of
\begin{align*}
    m_A=\sum_{B \in \M^b} \frac{k_{A B}^{+} m_{\Phi(A B)}}{k_{A B}^{-}+m_{\Phi(A B)}}, \qquad A \in \M^a,
\end{align*}
and for the matrix $M= \left( M_{A,A^{\prime}}\right)_{A,A^{\prime}}$, indexed by memory blocks, with entries defined in \eqref{eq:main-results-omega}
\begin{align*}
    Mm = m,
\end{align*}
and there exists a positive left eigenvector $\ell = (\ell_A)_{A \in \M^a}$, unique up to multiplication by a positive constant, such that
\begin{align}
\label{fvuierfueowde}
    \ell^{\top} M =\ell^{\top}.
\end{align}
\end{proposition}

The quantities $m_A$ admit a natural probabilistic interpretation.
When the terminal memory block is $A$, a block $B$
attaches at rate $k_{AB}^+$ and, once attached, is
permanently retained with probability $1-F_{AB}$.
Thus, each term $k_{AB}^+(1-F_{AB})$ is the attachment
rate of $B$ weighted by its probability of permanent
retention. Summing over all possible blocks $B$ gives $m_A$.

\begin{proof}

According to Proposition~\ref{proposition 434343}, for fixed $B_1 \in \M^b$ and $A \in \M^a$,
\begin{align*}
    &\left(k_{B_1 A}^{-} + \sum_{B \in \M^b} k_{A B}^{+} \right) F_{B_1 A} = k_{B_1 A}^{-} + F_{B_1 A} \sum_{B \in \M^b} k_{A B}^{+}  F_{A B}, \\
    &k_{B_1 A}^{-} \left(1 - F_{B_1 A} \right) = F_{B_1 A} \left(\sum_{B \in \M^b} k_{A B}^{+} -\sum_{B \in \M^b}  k_{A B}^{+} F_{A B}\right) .
\end{align*}
Thus,
\begin{align*}
    \frac{k_{B_1 A}^{-} \left(1 - F_{B_1 A} \right)}{F_{B_1 A}} = m_A,
\end{align*}
which means $m_A$ depends only on the terminal memory block $A$. Therefore, we have for any $A \in \M^a$ and $B \in \M^b$,
\begin{align*}
    &F_{B A} = \frac{k_{B A}^{-}}{k_{B A}^{-} + m_A}, \quad 1-F_{B A} = \frac{m_A}{k_{B A}^{-} + m_A}, \\
    &F_{A B} = \frac{k_{AB}^{-}}{k_{AB}^{-} + m_{\Phi\left(AB\right)}}, \quad 1-F_{A B} = \frac{m_{\Phi\left(AB\right)}}{k_{AB}^{-} + m_{\Phi\left(AB\right)}}.
\end{align*}
For each block $AB \in \mathcal{C}$,
\begin{align*}
    \omega_{AB} := \frac{k_{AB}^+}{k_{AB}^-} F_{AB} = \frac{k_{AB}^{+}}{k_{AB}^{-} + m_{\Phi\left(AB\right)}}.
\end{align*}
Using the expression for $F_{AB}$ derived above, we obtain for any $A \in \M^a$,
\begin{align*} 
    m_A &= \sum_{B \in \M^b} k_{A B}^{+} - \sum_{B \in \M^b} k_{A B}^{+} F_{A B} \\
    &= \sum_{B \in \M^b} k_{A B}^{+} (1-F_{A B}) \\
    &= \sum_{B \in \M^b} k_{A B}^{+} \frac{m_{\Phi\left(AB\right)}}{k_{AB}^{-} + m_{\Phi\left(AB\right)}} \\
    &= \sum_{B \in \M^b} \omega_{AB} m_{\Phi\left(AB\right)} \\
    &= \sum_{A^{\prime} \in \M^a} \left(\sum_{\substack{B \in \M^b \\ B:\Phi(AB)=A^{\prime}}}\omega_{AB}\right) m_{A^{\prime}} \\
    &= \sum_{A^{\prime} \in \M^a}  M_{A,A^{\prime}} m_{A^{\prime}}.
\end{align*}
Thus,
\begin{align*}
    Mm = m
\end{align*}
and
\begin{align}
\label{cjidfghrodw9t}
     m_A = \sum_{B \in \M^b} k_{A B}^{+} \frac{m_{\Phi\left(AB\right)}}{k_{AB}^{-} + m_{\Phi\left(AB\right)}}.
\end{align}
In the transient regime, since for any $A \in \M^a$,
\begin{align*}
    m_A 
    = \sum_{B \in \M^b} k_{A B}^{+} (1-F_{A B}),
\end{align*}
and $0 < F_{AB} < 1$ for any $B \in \M^b$, $m$ is strictly positive. To verify the uniqueness of $m$, we assume $m^{\star}$ and $\hat{m}$ are two different strictly positive solutions to \eqref{cjidfghrodw9t}, and set
\begin{align*}
    \zeta = \max_{A \in \M^a} \frac{m_A^{\star}}{\hat{m}_A}.
\end{align*}
If $\zeta > 1$, for any $A \in \M^a$, $m_A^{\star} \leq \zeta \hat{m}_A$. For each $k>0$, we have $f(t) =\frac{t}{k+t}$ is strictly increasing on $\left(0,\infty\right)$. Moreover, when $\zeta > 1$,
\begin{align*}
    \frac{\zeta t}{k + \zeta t} < \frac{\zeta t}{k + t}.
\end{align*}
Then for any $A \in \M^a$,
\begin{align*}
    m_A^{\star} &= \sum_{B \in \M^b} k_{A B}^{+} \frac{m^{\star}_{\Phi\left(AB\right)}}{k_{AB}^{-} + m^{\star}_{\Phi\left(AB\right)}} \\
    & \leq \sum_{B \in \M^b} k_{A B}^{+} \frac{\zeta \hat{m}_{\Phi\left(AB\right)}}{k_{AB}^{-} + \zeta \hat{m}_{\Phi\left(AB\right)}} \\
    & < \zeta \sum_{B \in \M^b} k_{A B}^{+} \frac{\hat{m}_{\Phi\left(AB\right)}}{k_{AB}^{-} + \hat{m}_{\Phi\left(AB\right)}} = \zeta \hat{m}_A .
\end{align*}
This contradicts the definition of $\zeta$ since the maximum should be attained. Thus $\zeta \leq 1$ and $m^{\star} \leq \hat{m}$. Interchanging the two solutions $m^{\star}$ and $\hat{m}$ yields $\hat{m} \leq m^{\star}$. Hence, $m^{\star} = \hat{m}$ and the uniqueness of the strictly positive solution to \eqref{cjidfghrodw9t} has been proved.

If $M$ is a $1 \times 1$ matrix, then $M m = m$ with $m>0$ immediately gives $M=\left[1\right]$. If $M$ has the order at least $2$, since $M m = m$ with $m$ strictly positive, and $M$ is nonnegative and irreducible, according to Perron-Frobenius theorem \cite[Theorem 8.4.4]{horn2012matrix}, $\rho(M)=1$. In either case, $\rho(M)=1$ and there exists a positive left eigenvector $\ell = (\ell_A)_{A \in \M^a}$, unique up to multiplication by a positive constant, such that
\begin{align*}
    \ell^{\top} M =\ell^{\top}.
\end{align*}
    
\end{proof}

\begin{proposition}
    \label{stationary transformation}
    The stationary distribution in ~\eqref{stationary_general} is given by
    \begin{align*}
    \bar{\pi}_{AB} = \frac{\ell_A\omega_{AB}m_{\Phi(AB)}}{\ell^{\top} m}, \qquad AB \in \mathcal{C}.
    \end{align*}
\end{proposition}

\begin{proof}
Since we have for any $U \in \mathcal{C}$,
\begin{align*}
    k_{U}^{-} \left(1 - F_{U} \right) = m_{\Phi(U)} F_{U},
\end{align*}
then if $\Phi(U) = A$,
\begin{align*}
V_{U,AB} :
&= F_{U} \cdot \frac{1 - F_{A B}}{1 - F_{U}} \cdot \frac{k_{A B}^{+}}{k_{U}^{-}} =\frac{\omega_{AB}m_{\Phi(AB)}}{m_A}.
\end{align*}
Since $M m =m$,
\begin{align*}
    \sum_{A \in \M^a} \sum_{B \in \M^b} \bar{\pi}_{AB} &= \frac{1}{\ell^{\top} m} \sum_{A \in \M^a} \ell_A \sum_{B \in \M^b} \omega_{AB}m_{\Phi(AB)} \\
    & = \frac{1}{\ell^{\top} m}  \sum_{A \in \M^a}  \ell_A m_A = 1.
\end{align*}
Since $\ell^{\top} M =\ell^{\top}$,
\begin{align*}
    \sum_{\substack{U \in \mathcal{C} \\ \Phi(U)=A}} \bar{\pi}_{U} & = \frac{m_A}{\ell^{\top} m} \sum_{A^{\prime} \in \M^a} \ell_{A^{\prime}} \sum_{\substack{B \in \M^b \\ \Phi(A^{\prime} B)=A}}  \omega_{A^{\prime} B} \\
    &=\frac{m_A}{\ell^{\top} m} (\ell^{\top} M)_A = \frac{\ell_A m_A}{\ell^{\top} m}.
\end{align*}
Then
\begin{align*}
    \left(\bar{\pi} V \right)_{AB} &=  \sum_{\substack{U \in \mathcal{C} \\ \Phi(U)=A}} \bar{\pi}_{U} \frac{\omega_{AB}m_{\Phi(AB)}}{m_A} \\
    &= \frac{\ell_A \omega_{AB}m_{\Phi(AB)}}{\ell^{\top} m} \\
    & = \bar{\pi}_{AB},
\end{align*}
$\bar{\pi}$ satisfies ~\eqref{stationary_general}.
\end{proof}

At this point, we have determined the stationary distribution of the chain $\{C(W_k)\}_{k\ge 1}$, which describes the limiting frequency of cone types along the boundary process $W$.
In particular, by the ergodic theorem, for each $U\in\mathcal{C}$, almost surely,
\begin{align*}
    \lim_{k\to\infty}\frac{\beta_U(W_k)}{k}
    =
    \lim_{k\to\infty}\frac{1}{k}
    \sum_{j=1}^k
    \mathbf{1}_{U}(C(W_j))
    =\bar{\pi}_U.
\end{align*}
It remains to show that these limiting block proportions
coincide with those of the original continuous-time
process $X$, from which the limiting monomer proportions
will follow.

\begin{proof}[Proof of Theorem \ref{thm:proportion}]
Define
\begin{align*}
    J_t = \max\{n \geq 0 \mid \tau_n \le t\}
\end{align*}
to be the number of jumps of $X$ up to time $t$.
Since $X_t=Z_{J_t}$, for each $U\in\mathcal{C}$ and whenever $|X(t)|>0$, we have
\begin{align*}
    \pi_U(t)
    =
    \frac{\beta_U(X(t))}{|X(t)|}
    =
    \frac{\beta_U(Z_{J_t})}{|Z_{J_t}|},
\end{align*}
Because $J_t\to\infty$ almost surely
\cite{norris1998markov}, it suffices to show that
\begin{align}
    \lim_{n\to\infty}
    \frac{\beta_U(Z_n)}{|Z_n|}
    =\bar{\pi}_U
    \quad\text{almost surely}.
    \label{eq:step1}
\end{align}
As above, let $e_k$ be the last time $Z$ visits level $k$
and, for all sufficiently large $n$, define
\begin{align*}
    \boldsymbol{\hat k}(n) = \max\{k : e_k \le n\}.
\end{align*}
Then $\boldsymbol{\hat k}(n) \to \infty$ as
$n\to \infty$ almost surely
\cite[Page 295]{woess2009denumerable}, and so
\begin{align}
    \lim_{n\to\infty}
    \frac{\beta_U(W_{\boldsymbol{\hat k}(n)})}
    {\boldsymbol{\hat k}(n)}
    =
    \lim_{k\to\infty}
    \frac{\beta_U(W_k)}{k}
    =\bar{\pi}_U
    \quad\text{almost surely}.
    \label{hddjchdjcdf}
\end{align}

First note that $Z_n\in\mT_{W_{\boldsymbol{\hat k}(n)}}$,
i.e., the first $\boldsymbol{\hat k}(n)$ overlapping
blocks of $Z_n$ coincide with those of
$W_{\boldsymbol{\hat k}(n)}$.
Hence,
\begin{align*}
    \beta_U(W_{\boldsymbol{\hat k}(n)})
    \leq \beta_U(Z_n).
\end{align*}
We also have the upper bound
\begin{align*}
    \beta_U(Z_n)
    \leq \beta_U(W_{\boldsymbol{\hat k}(n)})
    +|Z_n|-\boldsymbol{\hat k}(n)
    \leq \beta_U(W_{\boldsymbol{\hat k}(n)})
    +n
    -e_{\boldsymbol{\hat k}(n)}
    \leq \beta_U(W_{\boldsymbol{\hat k}(n)})
    +e_{\boldsymbol{\hat k}(n)+1}
    -e_{\boldsymbol{\hat k}(n)}.
\end{align*}
Dividing by $\boldsymbol{\hat k}(n)$ gives
\begin{align}
    \frac{\beta_U(W_{\boldsymbol{\hat k}(n)})}
    {\boldsymbol{\hat k}(n)}
    \leq
    \frac{\beta_U(Z_n)}
    {\boldsymbol{\hat k}(n)}
    \leq
    \frac{\beta_U(W_{\boldsymbol{\hat k}(n)})}
    {\boldsymbol{\hat k}(n)}
    +
    \frac{e_{\boldsymbol{\hat k}(n)+1}
    -e_{\boldsymbol{\hat k}(n)}}
    {\boldsymbol{\hat k}(n)}.
    \label{fhfjcdc}
\end{align}
By \cite[Page 295]{woess2009denumerable},
\begin{align*}
    \lim_{n\to\infty}
    \frac{e_{\boldsymbol{\hat k}(n)+1}
    -e_{\boldsymbol{\hat k}(n)}}
    {\boldsymbol{\hat k}(n)}
    =0
    \quad\text{almost surely}.
\end{align*}
Hence, by \eqref{hddjchdjcdf}, \eqref{fhfjcdc},
and the squeeze theorem,
\begin{align*}
    \lim_{n\to\infty}
    \frac{\beta_U(Z_n)}{\boldsymbol{\hat k}(n)}
    =\bar{\pi}_U
    \quad\text{almost surely}.
\end{align*}
Similarly, we have
\begin{align*}
    1\leq \frac{|Z_n|}{\boldsymbol{\hat k}(n)}
    \leq 1+
    \frac{e_{\boldsymbol{\hat k}(n)+1}
    -e_{\boldsymbol{\hat k}(n)}}
    {\boldsymbol{\hat k}(n)},
\end{align*}
and hence
\begin{align*}
    \lim_{n\to\infty} \frac{|Z_n|}{\boldsymbol{\hat k}(n)} = 1
\end{align*}
almost surely.
Combining these two limits yields \eqref{eq:step1},
and therefore
\begin{align*}
    \lim_{t\to\infty} \pi_U(t)  =  \bar{\pi}_U
\end{align*}
almost surely. Finally, since each overlapping block $U = AB \in \mathcal{C}$ contributes precisely the monomers in $B$,
we have
\begin{align*}
    N_i^X(t)
    =
    N_i^{\text{seed}}
    +\sum_{A\in\M^a}
    \sum_{B\in\M^b}
    N_i^B\beta_{AB}(X(t)).
\end{align*}
Dividing by $L_0+b|X(t)|$ and using the fact that
$|X(t)|\to\infty$ almost surely, we obtain
\begin{align*}
    \lim_{t\to\infty}\sigma_i(t)
    =
    \frac{1}{b}
    \sum_{A\in\M^a}
    \sum_{B\in\M^b}
    N_i^B\bar{\pi}_{AB}
    \quad\text{almost surely}.
\end{align*}
This completes the proof.
\end{proof}

\section{Asymptotic growth rate}
\label{Asymptotic Growth Rate}

In this section, we are interested in the asymptotic growth rate of the polymer in the transient regime. Recall that $|X(t)|$ denotes the number of blocks in its overlapping-block representation. Specifically, we ask whether there exists a constant $v \in (0, \infty)$ such that
\begin{align*}
    \lim_{t \to \infty} \frac{|X(t)|}{t} = v, \quad \text{almost surely},
\end{align*}
and we want to characterize the value of $v$. The corresponding growth velocity in monomers per unit time is
\begin{align*}
    \lim_{t \to \infty} \frac{L_0+b|X(t)|}{t} =b v, \quad \text{almost surely}.
\end{align*}
Throughout this section, we write $\mathcal{C} = \M^{a+b}$, and we use the notation $k_U^{\pm} =  k_{A   B}^{\pm}$ for $U = AB \in \mathcal{C}$. Define
\begin{align*}
     q_U := k_U^- + \sum_{B \in \M^b} k_{\Phi(U)   B}^{+},
\end{align*}
so that $q_U$ is the exit rate from any state with terminal overlapping block $U$.

\begin{theorem}
\label{thm:velocity}
The asymptotic growth velocity is
\begin{align*}
    \lim_{t \to \infty} \frac{|X(t)|}{t} &= v = \frac{\ell^{\top} m}{\ell^{\top} \mathbf{1}}, \quad \text{almost surely}, \\
    \lim_{t \to \infty} \frac{b|X(t)|+L_0}{t} &=b v = b \cdot \frac{\ell^{\top} m}{\ell^{\top} \mathbf{1}}, \quad \text{almost surely},
\end{align*}
where $\ell$ and $m$ are given in Theorem \ref{thm:proportion}.
\end{theorem}

Woess~\cite[Theorem~9.100 and Exercise~9.101]
{woess2009denumerable} provides the asymptotic growth
rate of the embedded chain $Z$.
To obtain the growth rate of $X$, we must
also determine the average time between successive jumps.
Since the mean holding time depends on the terminal
overlapping block, this requires determining how frequently
$Z$ visits each cone type.
These frequencies, denoted by $\theta_U$ below, generally
differ from the limiting block proportions $\bar{\pi}_U$
obtained in Section~\ref{Limiting portion of each type of monomer}.
While $\bar{\pi}_U$ describes the frequency of $U$ among
the permanently retained blocks, $\theta_U$ accounts for
all visits to cone type $U$, including repeated visits
and visits to blocks that are subsequently removed.
Recall that $\tau_n$ is the time of the $n$-th jump of $X$, with $\tau_0 = 0$,  
and $Z_n = X(\tau_n)$ is the embedded DTMC.  
Define
\begin{align*}
    J_t := \max \left\{ n \geq 0 \,\middle|\, \tau_n \le t \right\},
\end{align*}
which represents the number of jumps of $X$ that have occurred at or before time $t$. Since $X_t = Z_{J_t}$, it follows that
\begin{align*}
    \lim_{t \to \infty} \frac{t}{|X_t|} = \lim_{t \to \infty} \frac{t}{|Z_{J_t}|},
\end{align*}
if the limits exist.

We begin by getting useful upper and lower bounds on the numerator $t$. The process $X$ is a CTMC and so its holding times are exponentially distributed. Since the $j+1$-th state visited by the chain is $Z_j$, we may denote these holding times via $H_{Z_j}$.  We then note that $\tau_{n+1} =\sum_{j=0}^n H_{Z_j}$, and so define $H^n := \sum_{j=0}^n H_{Z_j}$ and
\begin{align*}
    &(H^n)_U := \sum_{j=0}^n H_{Z_j} \cdot \mathbf{1}_{C_U}\!\left(C(Z_j)\right), \quad U \in \mathcal{C},\\
    &(H^n)_\root := \sum_{j=0}^n H_{Z_j} \cdot \mathbf{1}_{\root}(Z_j).
\end{align*}
The above give (i) the total amount of time the process has spent in states with various cone types up to time $\tau_{n+1}$ and (ii) the total amount of time the process has spent in the root.
Clearly,
\begin{align}
\label{fghfghfgh}
    H^n = (H^n)_\root+\sum_{U \in \mathcal{C}} (H^n)_U.
\end{align}
Moreover, $ H^{J_t - 1} \le t \le H^{J_t}$, and hence
\begin{align*}
    \frac{H^{J_t - 1}}{|Z_{J_t}|} 
    \;\leq\; \frac{t}{|Z_{J_t}|} 
    \;\leq\; \frac{H^{J_t}}{|Z_{J_t}|}.
\end{align*}
Applying the squeeze theorem, it therefore suffices to determine
\begin{align*}
    \lim_{t \to \infty} \frac{H^{J_t - 1}}{|Z_{J_t}|}  \quad  \text{ and } \quad \lim_{t \to \infty}\frac{H^{J_t}}{|Z_{J_t}|}.
\end{align*}
Note that because the process is transient, we have $\lim_{t \to \infty}  \frac{(H^{J_t-1})_\root}{|Z_{J_t}|} = 0$  and  $\lim_{t \to \infty}  \frac{(H^{J_t})_\root}{|Z_{J_t}|} = 0$ almost surely.  Hence, in view of \eqref{fghfghfgh}, our analysis  reduces to analyzing
\begin{align}
\label{sdjdfcjfcc}
    \lim_{t \to \infty}\frac{(H^{J_t - 1})_U}{|Z_{J_t}|} \quad \text{ and } \quad   \lim_{t \to \infty}\frac{(H^{J_t})_U}{|Z_{J_t}|}
\end{align}
for each monomer block $U$.
The arguments for the two limits in \eqref{sdjdfcjfcc} are essentially the same and so we only focus on the second.    

We require one more bit of notation. For each monomer block $U \in \mathcal{C}$, we let
\begin{align}
\label{eq:cone_counts}
    \chi_U(n) := \sum_{j=0}^n \mathbf{1}\left(C(Z_j)=C_U\right),
\end{align}
be the number of visits to polymers with terminal block $U$ in the first $n+1$ states of the process $Z$, and let $\chi_\root(n)$ be the number of visits to the root.
Since $J_t \to \infty$ almost surely as $t \to \infty$,  we have
\begin{align}
\label{eq:holding_time_limit}
    \lim_{t \to \infty} \frac{(H^{J_t})_U}{|Z_{J_t}|}
    = \lim_{n \to \infty} \frac{(H^n)_U}{|Z_n|}
    = \lim_{n \to \infty} \left( \frac{(H^n)_U}{\chi_U(n)} \cdot \frac{\chi_U(n)}{n} \cdot \frac{n}{|Z_n|} \right),
\end{align}
with probability one, so long as the limits exist.  Hence, it is sufficient to calculate the following three limits:
\begin{align*}
    \lim_{n\to \infty} \frac{(H^n)_U}{\chi_U(n)}, \qquad \lim_{n\to \infty} \frac{\chi_U(n)}{n}, \qquad \text{and}\qquad \lim_{n\to \infty} \frac{n}{|Z_n|}.
\end{align*}
The first of the above limits is straightforward. For each $U\in\mathcal{C}$, since $\bar{\pi}_U>0$,
the boundary process visits states with terminal overlapping block $U$ infinitely often almost surely.
As $W_k=Z_{e_k}$, it follows that
$\chi_U(n)\to\infty$ almost surely as $n\to\infty$. Hence, from the law of large numbers,
\begin{align*}
    \lim_{n\to \infty} \frac{(H^n)_U}{\chi_U(n)} = \frac{1}{q_U},\quad \text{almost surely}.
\end{align*}
Moreover, the third limit is known, and we simply cite a result (see \cite[Theorem 9.100, Exercise 9.101]{woess2009denumerable}).

\begin{lemma}
\label{thm:velocity_discrete}
    The following limit holds with probability one,
    \begin{align*}
        \lim_{n \to \infty} \frac{|Z_n|}{n} = \bar{v}, \quad \text{where} \quad \bar{v} = \left( \sum_{U \in \mathcal{C}} \bar{\pi}_U \cdot \frac{F_U}{\frac{k_U^-}{q_U} (1 - F_U)} \right)^{-1}.
    \end{align*}
\end{lemma}

The main difficulty lies in determining the limiting
occupation fractions $\lim_{n\to \infty} \frac{\chi_U(n)}{n}$.
Unlike the boundary cone-type process
$\{C(W_k)\}_{k\geq 1}$, the process
$\{C(Z_n)\}_{n\geq 0}$ is generally not Markov.
Indeed, upon detachment, the new terminal overlapping
block depends on monomers preceding the current
terminal block.
Consequently, the ergodic theorem for finite-state
Markov chains cannot be applied directly.
The following lemma establishes the almost-sure
convergence of these occupation fractions and
identifies their limits explicitly.

\begin{lemma}
    \label{middle term lemma}
    For every $U=AB \in \mathcal{C}$,
    \begin{align*}
        \lim_{n\to \infty} \frac{\chi_U(n)}{n}=\lim_{n\to \infty} \frac{\chi_{AB}(n)}{n} = \lim_{n \to \infty} \frac{\mathbb{E}_{\root}[\chi_{AB}(n)]}{n} = \theta_{AB},\quad \text{almost surely},
    \end{align*}
    where
    \begin{align*}
        \theta_{AB} = \frac{q_{AB} \omega_{AB} \ell_A}{\sum_{A^{\prime}\in \M^a} \sum_{B^{\prime}\in \M^b} q_{A^{\prime}B^{\prime}} \omega_{A^{\prime}B^{\prime}} \ell_{A^{\prime}}}.
    \end{align*}
\end{lemma}

We prove the lemma in two steps: 
\begin{enumerate}
    \item We first establish almost-sure convergence of
    the occupation fractions by augmenting the boundary
    cone-type process with the number of visits to cone
    type $U$ between successive last exit times.
    The resulting process is an irreducible positive
    recurrent Markov chain, to which the ergodic theorem
    applies.
\begin{proposition}
\label{ppppp 123123123}
    For any $AB \in \mathcal{C}$, $\lim_{n \to \infty} \frac{\chi_{AB}(n)}{n}$ exists almost surely.
\end{proposition}

\begin{proof}
   See Appendix \ref{AppendixProof1}.
\end{proof}

\item We then identify the limit through expectations and finish the proof of Lemma \ref{middle term lemma} in Appendix \ref{Proof_prop:ni_ratio_general}.

\end{enumerate}

\subsection{Proof of Theorem \ref{thm:velocity}}

\begin{proof}[Proof of Theorem \ref{thm:velocity}]
The proof essentially consists of plugging in the three pieces detailed above.  Noting that $\lim_{t\to\infty}\frac{(H^{J_t})_{\root}}{|Z_{J_t}|}=0$ almost surely, together with the three limits needed for \eqref{eq:holding_time_limit} above, we have that with probability one,
\begin{align*}
    \lim_{t \to \infty} \frac{H^{J_t}}{|Z_{J_t}|}
    = \lim_{t \to \infty} \sum_{U \in \mathcal{C}} \frac{(H^{J_t})_U}{|Z_{J_t}|} + \lim_{t \to \infty} \frac{(H^{J_t})_\root}{|Z_{J_t}|} 
    =\sum_{AB \in \mathcal{C}} \frac{1}{q_{AB}} \cdot \frac{q_{AB} \omega_{AB} \ell_A}{\sum_{A^{\prime}\in \M^a} \sum_{B^{\prime}\in \M^b} q_{A^{\prime}B^{\prime}} \omega_{A^{\prime}B^{\prime}} \ell_{A^{\prime}}} \cdot \frac{1}{\bar{v}} ,
\end{align*}
where, according to Lemma \ref{thm:velocity_discrete}, 
    \begin{align*}
        \frac{1}{\bar{v}} = \sum_{U \in \mathcal{C}} \bar{\pi}_U \cdot \frac{F_U}{\frac{k_U^-}{q_U} (1 - F_U)}  .
    \end{align*}
Since
\begin{align*}
    k_{U}^{-} \left(1 - F_{U} \right) = m_{\Phi(U)} F_{U},
\end{align*}
and the stationary distribution
\begin{align*}
    \bar{\pi}_{AB} = \frac{\ell_A\omega_{AB}m_{\Phi(AB)}}{\ell^\top m},
\end{align*}
we obtain
\begin{align*}
        \frac{1}{\bar{v}} &= \sum_{U \in \mathcal{C}} \bar{\pi}_U \cdot \frac{F_U}{\frac{k_U^-}{q_U} (1 - F_U)}  \\
        &= \sum_{U \in \mathcal{C}} \bar{\pi}_U \frac{q_U}{m_{\Phi(U)}} \\
        &= \frac{1}{\ell^\top m} \sum_{A \in \M^a} \sum_{B \in \M^b} q_{AB} \omega_{AB} \ell_A.
\end{align*}
Then we have the following almost sure limit 
    \begin{align*}
        &\lim_{t \to \infty} \frac{H^{J_t}}{|Z_{J_t}|} = \frac{\sum_{A \in \M^a} \sum_{B \in \M^b} \omega_{AB} \ell_A}{\ell^\top m} = \frac{\ell^\top M \mathbf{1}}{\ell^\top m} =  \frac{\ell^\top \mathbf{1}}{\ell^\top m},
    \end{align*} 
where the last equality follows from $\ell^\top M =\ell^\top$. Similarly, with probability one we also have
\begin{align*}
    \lim_{t \to \infty} \frac{H^{J_t - 1}}{|Z_{J_t}|}
    =\sum_{AB \in \mathcal{C}} \frac{1}{q_{AB}} \cdot \frac{q_{AB} \omega_{AB} \ell_A}{\sum_{A^{\prime}\in \M^a} \sum_{B^{\prime}\in \M^b} q_{A^{\prime}B^{\prime}} \omega_{A^{\prime}B^{\prime}} \ell_{A^{\prime}}} \cdot \frac{1}{\bar{v}} = \frac{\ell^\top \mathbf{1}}{\ell^\top m}.
\end{align*}
Recalling $\frac{H^{J_t - 1}}{|Z_{J_t}|} \leq \frac{t}{|Z_{J_t}|} \leq \frac{H^{J_t}}{|Z_{J_t}|}$, an application of the squeeze theorem completes the proof.  
\end{proof}

\begin{remark}
The growth velocity in Theorem~\ref{thm:velocity}
admits a natural probabilistic interpretation.
By Lemma~\ref{middle term lemma} and the same
holding-time and squeeze arguments used in the proof
of Theorem~\ref{thm:velocity}, we have, almost surely,
\begin{align*}
    &\lim_{t\to\infty}\frac{1}{t}
    \int_0^t \mathbf{1}_{\{C(X(s))=C_{AB}\}}\,ds\\
    &\quad =
    \frac{\frac{\theta_{AB}}{q_{AB}}}
    {\sum_{U\in\mathcal{C}} \frac{\theta_U}{q_U}} \\
    &\quad =
    \frac{\ell_A\omega_{AB}}
    {\sum_{A'\in\M^a}
    \sum_{B'\in\M^b}\ell_{A'}\omega_{A'B'}}\\
    &\quad =
    \frac{\ell_A\omega_{AB}}{\ell^\top M\mathbf{1}}
    =
    \frac{\ell_A\omega_{AB}}{\ell^\top\mathbf{1}},
\end{align*}
where we have used~\eqref{eq:main-results-omega}
and the identity $\ell^\top M=\ell^\top$.

Since the process is transient, the fraction of time
spent at the root tends to zero almost surely.
Then we obtain, almost surely,
\begin{align*}
    &\lim_{t\to\infty}\frac{1}{t}
    \int_0^t \mathbf{1}_{\{\Phi(X(s))=A\}}\,ds\\
    &\quad =
    \frac{\sum_{A'\in\M^a}
    \sum_{\substack{B\in\M^b\\\Phi(A'B)=A}}
    \ell_{A'}\omega_{A'B}}{\ell^\top\mathbf{1}}\\
    &\quad =
    \frac{(\ell^\top M)_A}{\ell^\top\mathbf{1}}
    =
    \frac{\ell_A}{\ell^\top\mathbf{1}}.
\end{align*}
Recalling the probabilistic interpretation of $m_A$,
the growth velocity
\begin{align*}
    v=\sum_{A\in\M^a}
    \frac{\ell_A}{\ell^\top\mathbf{1}}m_A
\end{align*}
is therefore a weighted average of $m_A$, with weights given by
the limiting fractions of time spent in states with the corresponding memory block $A$.
\end{remark}

\section{Discussion}
\label{Discussion}

Motivated by copolymerization with sequence-dependent attachment and detachment, we studied a class of models in which blocks of $b$ monomers are added or removed at rates depending on both the block involved and the $a$ monomers immediately preceding it. An overlapping-block representation allows us to formulate the process as a continuous-time Markov chain on an infinite rooted tree with finitely many cone types. First, we obtained criteria for positive recurrence, null recurrence, and transience. In the transient regime, we established almost-sure
limits for the overlapping-block proportions, monomer
proportions, and growth velocity, together with formulas
for computing them from the reaction rates.

For single-monomer reactions, earlier kinetic studies
derived equations for the partial velocities under
assumptions concerning the asymptotic factorization
of sequence probabilities~\cite{gaspard2016growth}.
Our analysis recovers these equations when $b=1$
and establishes almost-sure convergence of the limiting
proportions and growth velocity directly from the
underlying stochastic dynamics, without imposing these
assumptions. The framework also accommodates block reactions with
$b>1$ and provides a probabilistic interpretation of
the growth velocity.

We illustrated these results using the persistent copying
model of Poulton and coauthors~\cite{poulton2019nonequilibrium}, in which the copy separates from its template as it grows.
For this model, we characterized the parameter regimes
corresponding to positive recurrence, null recurrence,
and transience. In the transient regime, we recovered the previously derived expressions for the limiting composition and
growth velocity and established almost-sure convergence
of both quantities. More broadly, this work provides a rigorous probabilistic framework for copolymerization with finite sequence memory and block reactions, connecting earlier kinetic descriptions to the long-time behavior of stochastic processes.

Several questions remain open. First, the asymptotic results leave unresolved how large the fluctuations are for polymers of finite length. Second, allowing the reaction rates or memory dependence to vary along the polymer would bring the model closer to assembly on heterogeneous templates. Finally, following the approach of \cite{qureshi2023universal}, it would be useful to incorporate networks of intermediate reaction steps, including kinetic proofreading, and develop a thermodynamically consistent description of block attachment and detachment. 

These extensions would help connect the present theory to the finite lengths, sequence heterogeneity, and reaction mechanisms encountered in biological and synthetic assembly.

\section*{Acknowledgments}
PG was funded by JST CREST (JPMJCR2011), and JSPS grant No: 25H01365. 

This work was inspired by the authors' earlier paper~\cite{anderson2026mathematical}. The core mathematical ideas of the present manuscript were developed by the authors. The authors used ChatGPT (OpenAI) to assist with manuscript preparation, including language editing and improvements to clarity and presentation. All AI-assisted content was reviewed and revised by the authors, who take full responsibility for the final manuscript.

The authors thank David F. Anderson of the Department of Mathematics at the University of Wisconsin-Madison for his guidance, insightful discussions, and careful review of the manuscript. His comments and suggestions helped improve both the analysis and the presentation.

\section*{Data availability}

No datasets were generated or analyzed during the current study.

\bibliographystyle{plain}
\bibliography{references}

@book{norris1998markov,
  title={{Markov}  chains},
  author={Norris, James R.},
  number={2},
  year={1998},
  publisher={Cambridge university press}
}

@book{woess2009denumerable,
  title={Denumerable {Markov}  chains},
  author={Woess, Wolfgang},
  year={2009},
  publisher={European Mathematical Society Z{\"u}rich}
}

@article{anderson2026mathematical,
  title={Mathematical Analysis for a Class of Stochastic Copolymerization Processes},
  author={Anderson, David F. and Ma, Jingyi and Gagrani, Praful},
  journal={Bulletin of Mathematical Biology},
  volume={88},
  number={2},
  pages={15},
  year={2026},
  publisher={Springer}
}

@article{Nagnibeda2002RWOT,
  title={Random walks on trees with finitely many cone types},
  author={Nagnibeda, Tatiana and Woess, Wolfgang},
  journal={Journal of Theoretical Probability},
  volume={15},
  pages={383--422},
  year={2002},
  publisher={Springer}
}

@article{andrieux2008nonequilibrium,
  title={Nonequilibrium generation of information in copolymerization processes},
  author={Andrieux, David and Gaspard, Pierre},
  journal={Proceedings of the National Academy of Sciences},
  volume={105},
  number={28},
  pages={9516--9521},
  year={2008},
  publisher={National Academy of Sciences}
}

@article{esposito2010extracting,
  title={Extracting chemical energy by growing disorder: efficiency at maximum power},
  author={Esposito, Massimiliano and Lindenberg, Katja and Van den Broeck, Christian},
  journal={Journal of Statistical Mechanics: Theory and Experiment},
  volume={2010},
  number={01},
  pages={P01008},
  year={2010},
  publisher={IOP Publishing}
}

@article{gaspard2014kinetics,
  title={Kinetics and thermodynamics of first-order {Markov}  chain copolymerization},
  author={Gaspard, Pierre and Andrieux, David},
  journal={The Journal of chemical physics},
  volume={141},
  number={4},
  year={2014},
  publisher={AIP Publishing}
}

@article{gaspard2016kinetics,
  title={Kinetics and thermodynamics of living copolymerization processes},
  author={Gaspard, Pierre},
  journal={Philosophical Transactions of the Royal Society A: Mathematical, Physical and Engineering Sciences},
  volume={374},
  number={2080},
  pages={20160147},
  year={2016},
  publisher={The Royal Society}
}

@book{horn2012matrix,
  title={Matrix analysis},
  author={Horn, Roger A and Johnson, Charles R},
  year={2012},
  publisher={Cambridge university press}
}

@article{poulton2019nonequilibrium,
  title={Nonequilibrium correlations in minimal dynamical models of polymer copying},
  author={Poulton, Jenny M and Ten Wolde, Pieter Rein and Ouldridge, Thomas E},
  journal={Proceedings of the National Academy of Sciences},
  volume={116},
  number={6},
  pages={1946--1951},
  year={2019},
  publisher={National Academy of Sciences}
}

@article{abbondanzieri2005direct,
  title={Direct observation of base-pair stepping by {RNA} polymerase},
  author={Abbondanzieri, Elio A and Greenleaf, William J and Shaevitz, Joshua W and Landick, Robert and Block, Steven M},
  journal={Nature},
  volume={438},
  number={7067},
  pages={460--465},
  year={2005},
  publisher={Nature Publishing Group UK, London}
}

@article{kuhn2005real,
  title={Real-time measurements of actin filament polymerization by total internal reflection fluorescence microscopy},
  author={Kuhn, Jeffrey R and Pollard, Thomas D},
  journal={Biophysical journal},
  volume={88},
  number={2},
  pages={1387--1402},
  year={2005},
  publisher={Elsevier}
}

@article{ye2024optical,
  title={Optical sequencing of single synthetic polymers},
  author={Ye, Rong and Sun, Xiangcheng and Mao, Xianwen and Alfonso, Felix S and Baral, Susil and Liu, Chunming and Coates, Geoffrey W and Chen, Peng},
  journal={Nature Chemistry},
  volume={16},
  number={2},
  pages={210--217},
  year={2024},
  publisher={Nature Publishing Group UK, London}
}

@article{gnatt2002elongation,
  title={Elongation by {RNA} polymerase {II}: structure--function relationship},
  author={Gnatt, Averell},
  journal={Biochimica et Biophysica Acta (BBA)-Gene Structure and Expression},
  volume={1577},
  number={2},
  pages={175--190},
  year={2002},
  publisher={Elsevier}
}

@article{qureshi2023universal,
  title={A universal method for analyzing copolymer growth},
  author={Qureshi, Benjamin and Juritz, Jordan and Poulton, Jenny M and Beersing-Vasquez, Adrian and Ouldridge, Thomas E},
  journal={The Journal of Chemical Physics},
  volume={158},
  number={10},
  year={2023},
  publisher={AIP Publishing}
}

@article{gaspard2016growth,
  title={Growth and dissolution of macromolecular {Markov} chains},
  author={Gaspard, Pierre},
  journal={Journal of Statistical Physics},
  volume={164},
  number={1},
  pages={17--48},
  year={2016},
  publisher={Springer}
}

@article{zhou2020template,
  title={Template-directed copying of {RNA} by non-enzymatic ligation},
  author={Zhou, Lijun and O'Flaherty, Derek K and Szostak, Jack W},
  journal={Angewandte Chemie},
  volume={132},
  number={36},
  pages={15812--15817},
  year={2020},
  publisher={Wiley Online Library}
}

@article{whitehall1994hydrolytic,
  title={Hydrolytic cleavage of nascent {RNA} in {RNA} polymerase {III} ternary transcription complexes.},
  author={Whitehall, Simon K and Bardeleben, Carolyne and Kassavetis, George A},
  journal={Journal of Biological Chemistry},
  volume={269},
  number={3},
  pages={2299--2306},
  year={1994},
  publisher={Elsevier}
}

\appendix

\section{Green functions and reversibility}
\label{Green functions and reversibility}

Throughout Appendices~\ref{Green functions and reversibility}--\ref{Proof_prop:ni_ratio_general}, we assume that
$\alpha=\rho(R)>1$, so that both $X$ and its
embedded chain $Z$ are transient. In this section, we introduce the Green functions and the reversibility which will be used in the Appendix \ref{AppendixProof1} and \ref{Proof_prop:ni_ratio_general} later.

For any two states $x, y \in \mT$, we define the function
\begin{align*}
G(x, y) :=  \sum_{n=0}^{\infty} p^{(n)}(x, y),
\end{align*}
where $p^{(n)}(x, y) = P_x(Z_n = y)$.  Note that $G(x,y)$ gives the total expected number of visits to state $y$ given an initial condition of $x$.  From \cite[Section 2]{Nagnibeda2002RWOT}, we know  $G(x, y) < \infty$ for any $x, y \in \mT$ and we also know the following lemma holds.

\begin{lemma}\cite[Lemma 2.1]{Nagnibeda2002RWOT}
\label{G properties}
Let $F$ be the  function defined in \eqref{Sec4:F}. Then the following relations hold: for every admissible extension $x(AB) \in \mT$,
\begin{align}\label{relationship of G and F}
\begin{split}
    &F(x (AB), \root) = F(x (AB), x) \cdot F(x, \root) \quad \text{ if } x \neq \root,   \\
    &G(x, x)= \frac{1}{1 - F(x,x)},\\
    &G(x, y) = F(x, y) \cdot G(y, y) \quad \text{if } x \neq y.
\end{split}
\end{align}
\end{lemma}

We define recursively the following (reversible) measure,
\begin{align}
\label{measure}
    \mu(\root) = 1, \quad \text{and} \quad \mu(x) = \mu(x^{-}) \cdot \frac{p(x^{-}, x)}{p(x, x^{-})} \quad \text{for } x \neq \root.
\end{align}

\begin{corollary}
\label{reversibility}
    For any $y \in \mT$,
    \begin{align*}
        G(\root, y) \cdot \mu(\root) = G(y, \root) \cdot \mu(y).
    \end{align*}
\end{corollary}

\begin{proof}
    See Proof of Corollary 5.5 in \cite{anderson2026mathematical}.
\end{proof}

From Lemma~\ref{G properties} and Corollary~\ref{reversibility}, for any admissible state $y=x(AB)$, $x=y^-$ with $x \neq \root$,
\begin{align*}
    &G(\root,y) = \frac{\mu(y)}{\mu(\root)} G(y,\root) = \frac{\mu(y)}{\mu(r)}  F(y,\root) G(\root,\root) = \frac{\mu(y)}{\mu(r)}  F(y,x) F(x,\root) G(\root,\root), \\
    &G(\root,x) = \frac{\mu(x)}{\mu(\root)} G(x,\root) = \frac{\mu(x)}{\mu(r)}  F(x,\root) G(\root,\root).
\end{align*}
Taking the ratio and using the definition of $\mu$
\begin{align*}
    \frac{G(\root,y)}{G(\root,x)} &= \frac{\mu(y)}{\mu(x)} F(y,x) \\
    &= \frac{k_{AB}^+}{q(x)} \cdot \frac{q(y)}{k_{AB}^-} \cdot \frac{k_{AB}^-}{k_{AB}^+} \cdot \omega_{AB} \\
    &= \frac{q(y)}{q(x)}  \cdot \omega_{AB} \\
    &= \frac{q_{AB}}{q(x)}  \cdot \omega_{AB}.
\end{align*}
The identity also holds when $x=\root$. When $x=\root=A$, for any admissible state $y=(A B)$, $\root=y^-$,
\begin{align*}
    G(\root,y) & = \frac{\mu(y)}{\mu(\root)} G(y,\root) = \frac{\mu(y)}{\mu(r)}  F(y,\root) G(\root,\root),
\end{align*}
and
\begin{align*}
     \frac{G(\root,y)}{G(\root,\root)} &= \frac{\mu(y)}{\mu(\root)} F(y,\root) \\
    &= \frac{k_{A B}^+}{q(\root)} \cdot \frac{q(y)}{k_{A B}^-} \cdot \frac{k_{A B}^-}{k_{A B}^+} \cdot \omega_{AB} \\
    &= \frac{q(y)}{q(\root)}  \cdot \omega_{AB} \\
    &= \frac{q_{A B}}{q(\root)}  \cdot \omega_{AB}.
\end{align*}
Thus, we have for any $x \in \mT$,
\begin{align}
\label{GD property}
    \frac{G(\root,y)}{q_{A B}} = \omega_{AB} \frac{G(\root,x)}{q(x)}.
\end{align}

\section{Proof of Proposition~\ref{ppppp 123123123}}
\label{AppendixProof1}

We follow the argument in Section 5.1.2 in \cite{anderson2026mathematical}. We now introduce the following notation for a fixed block $U \in \mathcal{C}$ and distinct states $x, y \in \mT$, $x \neq y$:
\begin{align}
\label{S(x,y)}
\begin{split}
    &S_U^{(n)}(x, y) = \sum_{s=n}^{\infty} P_x\left( Z_s = y,\, Z_l \neq y \ \text{for } 0 \le l < s,\, \sum_{r=0}^{s-1} \mathbf{1}_{\left(C(Z_r) = C_U\right)} = n \right),\\
    &S_U(x, y) = \sum_{n=0}^{\infty} S_U^{(n)}(x, y), \\
    &S_U^{\prime}(x, y) = \sum_{n=0}^{\infty} n\, S_U^{(n)}(x, y).
\end{split}
\end{align}

\begin{remark}  
$S_U^{(n)}(x, y)$ denotes the probability that the process $Z$ visits $y$ for the \emph{first} time after at least $n$ steps, having visited polymers with terminal overlapping block $U$ exactly $n$ times before arriving at $y$.
\end{remark}

Similarly, for $U \in \mathcal{C}$, we define
\begin{align}
\label{T(x,y)}
\begin{split}
    &T_U^{(n)}(x, y) = \sum_{s=n}^{\infty} P_x\left( Z_s = y,\, \sum_{r=1}^{s} \mathbf{1}_{\left(C(Z_r) = C_U\right)} = n \right),\\
    &T_U(x, y) = \sum_{n=0}^{\infty} T_U^{(n)}(x, y).
\end{split}
\end{align}

\begin{remark} 
$T_U^{(n)}(x, y)$ is the expected number of visits to $y$ by the process $Z$ starting at $x$, counting only those visits at which the accumulated number of visits to polymers with terminal overlapping block $U$ equals $n$. This accumulated number of visits includes the current visit but excludes the initial state $x$.
\end{remark}

With these definitions, we can now observe the following relationships:
\begin{proposition}
\label{prop:768768}
For any $x, y \in \mT$, $x \neq y$, and every $U \in \mathcal{C}$, $S_U(x, y)=F(x, y) \leq 1$.
\end{proposition}

\begin{proof} 
Let $x,y\in \mT$ with $x\ne y$. Fix $U \in \mathcal{C}$. Moreover, a straightforward calculation yields
\begin{align*}
    F(x,y) &= P_x(\text{$Z$ eventually hits $y$ in finite time})= \sum_{s=0}^\infty P_x(Z_s = y, Z_l \ne y \text{ for } 0 \leq l < s)\\
    &= \sum_{s=0}^\infty \sum_{n=0}^\infty P_x\left(Z_s = y, Z_l \ne y \text{ for } 0\leq l < s, \sum_{r=0}^{s-1} \mathbf{1}_{\left(C\left(Z_r\right)=C_U\right)}=n\right) \\
    &= \sum_{n=0}^\infty \sum_{s=0}^\infty P_x\left(Z_s = y, Z_l \ne y \text{ for } 0\leq l < s, \sum_{r=0}^{s-1} \mathbf{1}_{\left(C\left(Z_r\right)=C_U\right)}=n\right) \\
    &= \sum_{n=0}^\infty \sum_{s=n}^\infty P_x\left(Z_s = y, Z_l \ne y \text{ for } 0\leq l < s, \sum_{r=0}^{s-1} \mathbf{1}_{\left(C\left(Z_r\right)=C_U\right)}=n\right) \\
    &= \sum_{n=0}^\infty S_U^{(n)}(x,y) =S_U(x,y).
\end{align*}
\end{proof}

\begin{proposition}
For every $U \in \mathcal{C}$ and any $x, y \in \mT$, $x \neq y$, $T_U(x, y)=G(x, y)< \infty$ .
\end{proposition}
\begin{proof}
Since $Z$ is transient, $G(x,y)<\infty$ for any $x, y \in \mT$. By a similar argument as in the proof of Proposition \ref{prop:768768} above, for any $x, y \in \mT$, $U \in \mathcal{C}$,
\begin{align*}
    G(x, y)&=\sum_{s=0}^{\infty} p^{(s)}(x, y)=\sum_{s=0}^{\infty} P_x\left(Z_s=y\right)
    =\sum_{n=0}^{\infty}\sum_{s=n}^{\infty} P_x\left(Z_s=y, \sum_{r=1}^s \mathbf{1}_{\left(C\left(Z_r\right)=C_U\right)}=n\right)\\
    &=\sum_{n=0}^{\infty}T_U^{(n)}(x, y) =T_U(x, y).
\end{align*}
\end{proof}

\begin{proposition}
\label{njfdvhjfdv}
    For  $x, y \in \mT$, with $x \neq y$, let  $F^{\prime}(x, y)=\sum_{n=0}^{\infty} n f^{(n)}(x, y)$.  Then, for any $U \in \mathcal{C}$, $S_U^{\prime}(x, y) \leq F'(x,y)$ .
\end{proposition}

\begin{proof}
    Let $x, y \in \mT$, with $x \neq y$.  For any $U \in \mathcal{C}$,
    \begin{align*}
        S_U^{\prime}(x, y) &=  \sum_{n=0}^{\infty} n S_U^{(n)}(x,y) = \sum_{n=0}^{\infty} n \sum_{s=n}^{\infty} P_x \left( Z_s = y, \ Z_l \neq y \text{ for } 0 \le l < s, \sum_{r=0}^{s-1} \mathbf{1}_{\left(C\left(Z_r\right)=C_U\right)}=n \right) \\
        &= \sum_{n=0}^{\infty}  \sum_{s=n}^{\infty} n P_x \left( Z_s = y, \ Z_l \neq y \text{ for } 0 \le l < s, \sum_{r=0}^{s-1} \mathbf{1}_{\left(C\left(Z_r\right)=C_U\right)}=n \right) \\
        &= \sum_{s=0}^{\infty} \sum_{n=0}^{s} n P_x \left( Z_s = y, \ Z_l \neq y \text{ for } 0 \le l < s, \sum_{r=0}^{s-1} \mathbf{1}_{\left(C\left(Z_r\right)=C_U\right)}=n \right) \\
        &\leq \sum_{s=0}^{\infty} \sum_{n=0}^{s} s P_x \left( Z_s = y, \ Z_l \neq y \text{ for } 0 \le l < s, \sum_{r=0}^{s-1} \mathbf{1}_{\left(C\left(Z_r\right)=C_U\right)}=n \right) \\
        &= \sum_{s=0}^{\infty} s \sum_{n=0}^{s}  P_x \left( Z_s = y, \ Z_l \neq y \text{ for } 0 \le l < s, \sum_{r=0}^{s-1} \mathbf{1}_{\left(C\left(Z_r\right)=C_U\right)}=n \right) \\
        &= \sum_{s=0}^{\infty} s P_x \left( Z_s = y, \ Z_l \neq y \text{ for } 0 \le l < s \right) = \sum_{s=0}^{\infty} s f^{(s)}(x,y) = F^{\prime}(x,y).\qedhere
    \end{align*}
\end{proof}

\begin{remark}
For any $x \in \mT \backslash \{\root\}$, the quantity $S_U^{(n)}(x, x^-)$  only depends upon the path of the process up to and including the first hitting time of $x^-$ when starting from $x$.  
By the tree structure of our process, all transitions  occur along the edges inside the subtree $T_x$.
Once the cone type of $T_x$ is known, the transition probabilities along these edges are fully determined, and hence the probability $S_U^{(n)}(x, x^-)$ is also determined.  
From this, we see that for each $V \in \mathcal{C}$ and any admissible state $x(V)$, all values $S_U^{(n)}(x (V), x)$ are identical.  
Therefore, $S_U^{(n)}(x, x^-)$ depends only on  $n$, $U$ and the cone type of $T_x$.  
In particular, for each $V\in\mathcal{C}$ and
every admissible state $x(V)$, we have
\begin{align}
\label{S_i_def_general}
\begin{split}
    &0<S_U^V := S_U(x (V), x) = F(x (V), x) = F_V < 1, \\
    &0<(S_U^V)^{\prime} := S_U^{\prime}(x (V), x) \leq F_V^{\prime} :=F^{\prime}(x (V), x) < \infty,
\end{split}
\end{align}
where the bound $F^{\prime}(x (V), x) < \infty$ follows from \cite[Lemma 9.98]{woess2009denumerable}.
\end{remark}

With the quantities $S_U^{(n)}(x,y)$ defined in \eqref{S(x,y)}, we can now describe the transition mechanism of the process $\left(W_k,\chi_U(e_k)\right)_{k \geq 1}$.  This is one of our main results.  We note that this result is similar to Proposition 9.55 in \cite{woess2009denumerable} where it was shown that $(W_k, e_k)$ is a Markov chain. Here we are studying $\left(W_k,\chi_U(e_k)\right)$.  This difference is subtle but critical.

\begin{proposition}
\label{transition prob. d}
    For each $U \in \mathcal{C}$, the process $\left(W_k,\chi_U(e_k)\right)_{k \geq 1}$ is a Markov chain.
    In particular, for $x, y \in \mT$ with $|x| = k \geq 1$ and $y^{-} = x$ (so $|y| = k+1$), and $m, n \in \mathbb{Z}_{\geq 0}$ with $n \geq m$, the transition probability is
    \begin{align*}
        P_\root&\left(W_{k+1} = y,\, \chi_U(e_{k+1}) = n \,\middle|\, W_k = x,\, \chi_U(e_k) = m\right) \\
        & = \frac{p(x, y)}{p\left(x, x^{-}\right)}
        \left( \frac{F\left(x, x^{-}\right)}{1 - F\left(x, x^{-}\right)} \right)
        \left( \frac{1 - F(y, x)}{F(y, x)} \right)
        S_U^{(n-m)}(y, x),
    \end{align*}
    where $S_U^{(n-m)}(y, x)$ is defined at \eqref{S(x,y)}:
    \begin{align*}
        S_U^{(n-m)}(y, x) 
        &= \sum_{s = n-m}^{\infty} 
        P_y\left(
            Z_s = x,\ 
            Z_l \neq x \ \text{ for } 0 \leq l < s,\ 
            \sum_{r = 0}^{s-1} \mathbf{1}_{\left(C(Z_r) = C_U\right)} = n - m
        \right).
    \end{align*}
\end{proposition}

\begin{proof}[Proof of Proposition \ref{transition prob. d}]
Fix $U \in \mathcal{C}$. Let $x, y \in \mT$ with $|x| = k \geq 1$ and $y^{-} = x$. Then for all $m, n \in \mathbb{Z}_{\geq 0}$ with $n \geq m$, we have
\begin{align}
\begin{split}
\label{eq:8769876a}
    P_\root(W_{k+1} = y, \chi_U(e_{k+1}) = n& \mid W_k = x, \chi_U(e_{k}) = m)\\
    &= \frac{P_\root(W_{k+1} = y, \chi_U(e_{k+1}) = n, W_k = x, \chi_U(e_{k}) = m)}{P_\root(W_k = x, \chi_U(e_{k}) = m)}.
    \end{split}
\end{align}
We handle the numerator and denominator separately.  We begin with the denominator $P_\root(W_k=x, \chi_U(e_k)=m)$.
Partitioning on $e_k$ yields
\begin{align}\label{FFF_d}
    P_\root(W_k = x, \chi_U(e_{k}) = m)    = \sum_{l = m}^{\infty} P_\root(W_k = x, e_k = l, \chi_U(e_{k}) = m).
\end{align}
For $l \geq m \geq 0$, $k \geq 1$, the conditional probability formula and the Markov property yield
\begin{align}
    P_\root(W_k = x, &e_k = l, \chi_U(e_{k}) = m)\notag \\
    &= P_\root\left( Z_l = x,\ Z_r \in \mT_x \setminus \{x\} \ \forall r \geq l + 1,\ \sum_{r = 0}^l \mathbf{1}_{(C(Z_r) = C_U)} = m \right)\notag \\
    &= P_\root\left(Z_r \in \mT_{x}\backslash \{x\} \ \forall r \ge l +1\ \big|\ Z_l = x,\ \sum_{r=0}^{l} \mathbf{1}_{(C(Z_r)=C_U)} = m \right) \notag\\
    &\hspace{1em} \times P_\root\left(Z_l = x,\ \sum_{r=0}^{l} \mathbf{1}_{(C(Z_r)=C_U)} = m\right)\notag\\
    &= P_x( Z_r \in \mT_x \setminus \{x\} \ \forall r \geq 1 ) \times P_\root \left( Z_l = x,\ \sum_{r = 0}^l \mathbf{1}_{(C(Z_r) = C_U)} = m \right).
    \label{QQQ_d}
\end{align}
From \cite[Equation 4.1]{Nagnibeda2002RWOT} we have:
\begin{align*}
    P_x(Z_r \in \mT_x \setminus \{x\} \ \forall r \geq 1)
    = \sum_{y: y^{-} = x} p(x, y) \, (1 - F(y, x)) = p(x, x^{-}) \left( \frac{1}{F(x, x^{-})} - 1 \right).
\end{align*}
Substituting this into \eqref{QQQ_d} gives
\begin{align*}
    P_\root(W_k = x, e_k = l, \chi_U(e_{k}) = m)
    = p(x, x^{-})\left( \frac{1}{F(x, x^{-})} - 1 \right)
      P_\root\left( Z_l = x,\ \sum_{r = 0}^l \mathbf{1}_{(C(Z_r) = C_U)} = m \right).
\end{align*}
Returning to \eqref{FFF_d}:
\begin{align*}
    P_\root(W_k = x,  \chi_U(e_{k}) = m) &= \sum_{l=m}^{\infty} P_\root\left(W_k=x, e_k=l, \chi_U(e_k)=m\right) \\
    &\quad = p(x, x^{-})\left( \frac{1}{F(x, x^{-})} - 1 \right)
      \sum_{l = m}^{\infty} P_\root \left( Z_l = x,\ \sum_{r = 0}^l \mathbf{1}_{(C(Z_r) = C_U)} = m \right) \\
    &\quad = p(x, x^{-})\left( \frac{1}{F(x, x^{-})} - 1 \right)
      \sum_{l = m}^{\infty} P_\root \left( Z_l = x,\ \sum_{r = 1}^l \mathbf{1}_{(C(Z_r) = C_U)} = m \right)  \\
    &\quad = p(x, x^{-})\left( \frac{1}{F(x, x^{-})} - 1 \right) T_U^{(m)}(\root, x),
\end{align*}
where $T_U^{(m)}(\root, x)$ is defined at \eqref{T(x,y)}.

Now we are ready to study the numerator of \eqref{eq:8769876a}.
We begin by partitioning the event over the possible values of $e_k$ and $e_{k+1} - e_k$:
\begin{align*}
    &P_\root(W_k = x, W_{k+1} = y,\chi_U(e_k) = m, \chi_U(e_{k+1}) = n) \\    &= P_\root(W_k = x, W_{k+1} = y,\chi_U(e_k) = m,\chi_U(e_{k+1}) - \chi_U(e_k) = n - m) \\
    &= \sum_{l = m}^{\infty} \sum_{q = n - m}^{\infty} 
    P_\root(W_k = x, W_{k+1} = y, e_k = l, e_{k+1} - e_k = q, \chi_U(e_k) = m, \chi_U(e_{k+1}) - \chi_U(e_k) = n - m).
\end{align*}
Now we study the inner probability. For $l \geq m \geq 0$, $q \geq n - m \geq 0$, and $k \geq 1$, we have:
\begin{align*}
    &P_\root(W_k = x, W_{k+1} = y, e_k = l, e_{k+1} - e_k = q, \chi_U(e_k) = m, \chi_U(e_{k+1}) - \chi_U(e_k) = n - m) \\
    &= P_\root \left(
        \begin{aligned}
            &Z_l = x, \
            Z_{l + r} \in \mT_y \text{ for } r = 1, 2, \ldots, q - 1, \
            Z_{l + q} = y, \
            Z_{l + q + v} \in \mT_y \backslash \{y\} \ \forall\,v \geq 1, \\
            &\sum_{s = 0}^{l} \mathbf{1}_{(C(Z_s) = C_U)} = m, 
            \sum_{s = l + 1}^{l + q} \mathbf{1}_{(C(Z_s) = C_U)} = n - m
        \end{aligned}
    \right).
\end{align*}
Conditioning on the event
\begin{align*}
   \left\{Z_l = x,\ \sum_{s=0}^l \mathbf{1}_{\left(C(Z_s) = C_U\right)} = m\right\}
\end{align*}
and utilizing the Markov property yields
\begin{align*}
    &P_\root\left(W_k = x, W_{k+1} = y, e_k = l, e_{k+1} - e_k = q, \chi_U(e_k) = m,\ \chi_U(e_{k+1}) - \chi_U(e_k) = n - m\right) \\
    &= P_\root \left(
    \begin{aligned}
        &Z_{l+r} \in \mT_y \ \text{for } r = 1,\dots,q-1,\ 
        Z_{l+q} = y,\ 
        Z_{l+q+v} \in \mT_y \setminus \{y\} \ \forall\, v \geq 1, \\
        &\sum_{s=l+1}^{l+q} \mathbf{1}_{(C(Z_s) = C_U)} = n - m \big| Z_l = x,\ \sum_{s=1}^l \mathbf{1}_{(C(Z_s) = C_U)} = m
    \end{aligned}
    \right) \\
    &\hspace{.3in} \times P_\root\left(Z_l = x,\ \sum_{s=0}^l \mathbf{1}_{(C(Z_s) = C_U)} = m\right) \\
    &= P_x\left(
       \begin{aligned}
        &Z_r \in \mT_y \ \text{for } r = 1,\dots,q-1,\ 
        Z_q = y,\ 
        Z_{q+v} \in \mT_y \setminus \{y\} \ \forall\, v \geq 1, \\
        &\sum_{s=1}^q \mathbf{1}_{(C(Z_s) = C_U)} = n - m
       \end{aligned}
    \right) \\
    &\hspace{.3in} \times P_\root\left(Z_l = x,\ \sum_{s=1}^l \mathbf{1}_{(C(Z_s) = C_U)} = m\right).
\end{align*}
Similarly, we can split out the event 
\begin{align*}
     \left\{Z_{q+v} \in \mT_y \setminus \{y\} \ \forall\, v \geq 1\right\}
\end{align*}
using the conditional probability formula and the Markov property:
\begin{align}\label{TTT}
\begin{split}
    &P_\root\left(W_k = x, W_{k+1} = y, e_k = l, e_{k+1} - e_k = q, \chi_U(e_k) = m,\ \chi_U(e_{k+1}) - \chi_U(e_k) = n - m\right) \\
    &= P_x \left( Z_{q+v} \in \mT_y \setminus \{y\} \ \forall\, v \geq 1 \ \Big|\
        Z_r \in \mT_y \ \text{for } r = 1,\dots,q-1,\ Z_q = y, \sum_{s=1}^q \mathbf{1}_{(C(Z_s) = C_U)} = n - m
    \right) \\
    & \hspace{.3in} \times P_x \left(
        Z_r \in \mT_y \ \text{for } r = 1,\dots,q-1,\ Z_q = y,\
        \sum_{s=1}^q \mathbf{1}_{(C(Z_s) = C_U)} = n - m
    \right)\\
    &\hspace{.3in}  \times P_\root\left(Z_l = x,\ \sum_{s=1}^l \mathbf{1}_{(C(Z_s) = C_U)} = m\right) \\
    &= P_y\left(Z_v \in \mT_y \setminus \{y\} \ \forall\, v \geq 1\right) \\
    &\hspace{.3in} \times P_x\left(
        Z_r \in \mT_y \ \text{for } r = 1,\dots,q-1,\ Z_q = y,\
        \sum_{s=1}^q \mathbf{1}_{(C(Z_s) = C_U)} = n - m
    \right) \\
    &\hspace{.3in}  \times P_\root\left(Z_l = x,\ \sum_{s=1}^l \mathbf{1}_{(C(Z_s) = C_U)} = m\right).
\end{split}
\end{align}
From \cite[equation 4.1]{Nagnibeda2002RWOT}, we have for $W_k=x$ and $W_{k+1}=y$ (with $x=y^-$),
\begin{align}
\label{MMM}
    P_y\left(Z_v \in \mT_y \backslash\{y\} \ \forall\, v \geq 1\right) =\sum_{z: z^{-}=y} p(y, z)(1-F(z, y))= p\left(y, x\right)\left(\frac{1}{F(y, x)}-1\right).
\end{align}
We will postpone the analysis of the term 
\begin{align*}
    P_\root\left( Z_l = x, \ \sum_{s=1}^l \mathbf{1}_{\left(C(Z_s) = C_U\right)} = m \right)
\end{align*}
until later. For now, we focus on evaluating 
\begin{align*}
    P_x\left( Z_r \in \mT_y \ \text{for } r = 1, 2, \dots, q-1, \ Z_q = y, \ \sum_{s=1}^q \mathbf{1}_{\left(C(Z_s) = C_U\right)} = n - m \right).
\end{align*}
by making use of the reversibility property. From an argument analogous to the proof of Corollary~\ref{reversibility}, for any path of length $q$ with $z_0 = x$, $z_q = y$, and $p(z_s, z_{s+1}) > 0$ for all $s \in \{0, \dots, q-1\}$, the reversibility condition gives
\begin{align}
\label{KKK}
    \mu(x) \, p\left(x, z_1\right) p\left(z_1, z_2\right) \cdots p\left(z_{q-1}, y\right)
    = \mu(y) \, p\left(y, z_{q-1}\right) \cdots p\left(z_2, z_1\right) p\left(z_1, x\right).
\end{align}
Specifically, consider the set of paths 
\begin{align*}
    \bar{\Gamma}_{x,y}^{q,\,n-m} 
    := \{ (z_0,z_1,\dots,z_q) \in \mT^{q+1} \}
\end{align*}
of length $q$ such that  
$z_0 = x$, $z_q = y$, $p(z_s, z_{s+1}) > 0$ for all $s \in \{0, \dots, q-1\}$, $z_s \in \mT_y$ for all $s \in \{1, \dots, q-1\}$ and
\begin{align*}
    \sum_{s=1}^{q} \mathbf{1}_{\left(C(z_s) = C_U\right)} = n - m.
\end{align*}
Then we have
\begin{align*}
    P_x\bigg( Z_r \in& \mT_y \ \text{for } r = 1, 2, \dots, q-1, \ Z_q = y,\ 
    \sum_{s=1}^{q} \mathbf{1}_{\left(C(Z_s) = C_U\right)} = n - m \bigg) \\
    &= \sum_{(z_0, z_1, \dots, z_q) \in \bar{\Gamma}_{x,y}^{q,\,n-m}} 
       p(x, z_1) \cdots p(z_{q-1}, y) \\
    &= \sum_{(z_0, z_1, \dots, z_q) \in \bar{\Gamma}_{x,y}^{q,\,n-m}} 
       \frac{\mu(y)}{\mu(x)} \, p(y, z_{q-1}) \cdots p(z_1, x)
       \tag{by \eqref{KKK}} \\
    &= \sum_{(z_0, z_1, \dots, z_q) \in \bar{\Gamma}_{x,y}^{q,\,n-m}} 
       \frac{p(x, y)}{p(y, x)} \, p(y, z_{q-1}) \cdots p(z_1, x)
       \tag{by \eqref{measure}} \\
    &= \frac{p(x, y)}{p(y, x)} \,
       P_y\left( Z_r \in \mT_y \ \text{for } r = 1, 2, \dots, q-1, \ Z_q = x,\ 
       \sum_{s=0}^{q-1} \mathbf{1}_{\left(C(Z_s) = C_U\right)} = n - m \right).
\end{align*}
We now sum over the length $q$ from $n-m$ to $\infty$ of the path $\bar{\Gamma}_{x,y}^{q,n-m}$,
\begin{align}\label{SSS}
\begin{split}
    &\sum_{q=n-m}^{\infty} P_{x}\left(Z_r \in \mT_y \text{ for } r=1,2, \cdots, q-1, Z_q=y,\sum_{s=1}^{q} \mathbf{1}_{\left(C\left(Z_s\right)=C_U\right)}=n-m \right)\\
    &=\frac{p\left(x, y\right)}{p\left(y, x\right)}\sum_{q=n-m}^{\infty} P_{y}\left(Z_r \in \mT_y \text{ for } r=1,2, \cdots, q-1, Z_q=x,\sum_{s=0}^{q-1} \mathbf{1}_{\left(C\left(Z_s\right)=C_U\right)}=n-m \right)\\
    &=\frac{p\left(x, y\right)} {p\left(y, x\right)}\sum_{q=n-m}^{\infty} P_y\left(Z_r \neq x \text{
    for }r=1,2, \cdots, q-1, Z_q=x, \sum_{s=0}^{q-1} \mathbf{1}_{\left(C\left(Z_s\right)=C_U\right)}=n-m \right)\\
    &=\frac{p\left(x, y\right)}{p\left(y, x\right)} S_U^{(n-m)}\left(y, x\right).
\end{split}
\end{align}
The second equality holds because when $x = y^{-}$, the process $Z$ starting from $y$ must remain in $\mT_y$ before entering $x$ for the first time.

Now we come back to calculate $P_\root\left(W_k=x, W_{k+1}=y,\chi_U(e_{k+1})=n,\chi_U(e_k)=m\right)$:
\begin{align*}
    &P_\root\left(W_k = x,\, W_{k+1} = y,\, \chi_U(e_{k+1}) = n,\, \chi_U(e_{k}) = m\right) \\
    &= \sum_{l = m}^{\infty} \sum_{q = n - m}^{\infty} 
       P_\root \left( W_k = x,\, W_{k+1} = y,\, e_k = l,\, e_{k+1} - e_k = q, \chi_U(e_{k}) = m,\, \chi_U(e_{k+1}) - \chi_U(e_{k}) = n - m \right) \\
    &= \sum_{l = m}^{\infty} \sum_{q = n - m}^{\infty} 
       P_y\left( Z_v \in \mT_y \setminus \{y\} \ \forall\, v \geq 1 \right) \\
    &\hspace{.3in}  \times P_x\left( Z_r \in \mT_y \ \text{for } r = 1,\dots,q-1,\ Z_q = y,\
        \sum_{s=1}^q \mathbf{1}_{(C(Z_s) = C_U)} = n - m\right) \\
    &\hspace{.3in}  \times P_\root\left( Z_l = x,\, \sum_{s = 1}^l \mathbf{1}_{(C(Z_s) = C_U)} = m \right)
       \tag{by \eqref{TTT}} \\
    &= p(y, x)\left( \frac{1}{F(y, x)} - 1 \right) \times \sum_{l = m}^{\infty} P_\root\left( Z_l = x,\, \sum_{s = 1}^l \mathbf{1}_{(C(Z_s) = C_U)} = m \right) \\
    &\hspace{.3in}  \times \sum_{q = n - m}^{\infty} 
       P_x\left( Z_r \in \mT_y \ \text{for } r = 1, \dots, q - 1,\, Z_q = y,\,
       \sum_{s = 1}^q \mathbf{1}_{(C(Z_s) = C_U)} = n - m \right)
       \tag{by \eqref{MMM}} \\[0.6em]
    &= p(y, x)\left( \frac{1}{F(y, x)} - 1 \right) 
       T_U^{(m)}(\root, x) \,
       \frac{p(x, y)}{p(y, x)} \,
       S_U^{(n - m)}(y, x) 
       \tag{by \eqref{SSS} and \eqref{T(x,y)}} \\[0.6em]
    &= \left( \frac{1}{F(y, x)} - 1 \right) 
       T_U^{(m)}(\root, x) \,
       p(x, y) \,
       S_U^{(n - m)}(y, x).
\end{align*}

Collecting the above we have:
\begin{align}\label{TP}
\begin{split}
  P_\root(W_{k+1}=y,&\chi_U(e_{k+1})=n \mid W_k=x,\chi_U(e_k)=m )\\
  &=\frac{P_\root\left(W_{k+1}=y,\chi_U(e_{k+1})=n , W_k=x,\chi_U(e_k)=m\right)}{P_\root\left( W_k=x,\chi_U(e_k)=m\right)}\\
  &= \frac{T_U^{(m)}(\root, x) p(x, y) S_U^{(n-m)}(y, x)\left(\frac{1}{F(y, x)}-1\right)}{T_U^{(m)}(\root, x) p\left(x, x^{-}\right)\left(\frac{1}{F(x, x^-)}-1\right)}\\
  &= \frac{p(x, y)}{p\left(x, x^{-}\right)}\left(\frac{F\left(x, x^{-}\right)}{1-F\left(x, x^{-}\right)}\right)\left(\frac{1-F(y, x)}{F(y, x)}\right) S_U^{(n-m)}(y, x),
\end{split}
\end{align}
It remains to verify the Markov property. Let
\begin{align*}
    \mathcal{H}_k
    =
    \bigcap_{j=1}^k
    \{W_j=x_j,\chi_U(e_j)=m_j\},
\end{align*}
where $x_k=x$ and $m_k=m$, and
$\mathbb{P}_r(\mathcal{H}_k)>0$.
Repeating the above calculation with conditioning on
$\mathcal{H}_k$, the additional restrictions on the
history affect only the common factor
$T_U^{(m)}(r,x)$ in the numerator and denominator
of \eqref{TP}.
Indeed, on the event $\{e_k=l\}$, all previous last
exit times and their associated occupation counts are
determined by $Z_0,\ldots,Z_l$.
Thus, by the Markov property of $Z$ at the deterministic
time $l$, the modified common factor cancels, yielding
\begin{align*}
    &\mathbb{P}_\root\big(
    W_{k+1}=y,\chi_U(e_{k+1})=n
    \mid\mathcal{H}_k\big)\\
    &\quad =
    \mathbb{P}_\root\big(
    W_{k+1}=y,\chi_U(e_{k+1})=n
    \mid W_k=x,\chi_U(e_k)=m\big).
\end{align*}
The same argument remains valid if we additionally
condition on $\chi_U(e_0)$.
This establishes the Markov property and completes
the proof.

\end{proof}
Continuing, we denote the increment
\begin{align*}
    (\Delta_k)_U=\chi_U(e_{k})-\chi_U(e_{k-1}).
\end{align*}
We have the following proposition.
\begin{proposition}
    For each $U \in \mathcal{C}$, the process $\left(W_k, (\Delta_k)_U\right)_{k \geq 1}$ is a Markov chain.  In particular, for $x, y \in \mT$ with $|x|=k \geqslant 1$ and $y^{-}=x$ (so $|y| = k+1$), and $m, n \in \mathbb{Z}_{\geq 0}$, its transition probability is 
\begin{align*}
    &P_\root\left(W_{k+1}=y,\left(\Delta_{k+1}\right)_U=n \mid W_k=x,\left(\Delta_k\right)_U=m\right)\\
    &=\frac{p(x, y)}{p\left(x, x^{-}\right)}\left(\frac{F\left(x, x^{-}\right)}{1-F\left(x, x^{-}\right)}\right)\left(\frac{1-F(y, x)}{F(y, x)}\right) S_U^{(n)}(y, x).
\end{align*}
\end{proposition}

\begin{proof}
Let $x, y \in \mT$ with $|x| = k \geqslant 1$ and $y^{-} = x$.  
For all $m, n \in \mathbb{Z}_{\geq 0}$, we have
\begin{align*}
    P_\root(W_{k+1} = y,\, (\Delta_{k+1})_U = n 
    & \mid W_k = x,\, (\Delta_k)_U = m) \\
    &= \frac{P_\root(W_{k+1} = y,\, (\Delta_{k+1})_U = n,\, W_k = x,\, (\Delta_k)_U = m)}
            {P_\root(W_k = x,\, (\Delta_k)_U = m)}.
\end{align*}
We treat the numerator and denominator separately.
We first handle the denominator $P_\root(W_k = x,\, (\Delta_k)_U = m)$.  
Since $(\Delta_k)_U = \chi_U(e_{k}) - \chi_U(e_{k-1})$, partitioning on $\chi_U(e_{k-1})$ yields
\begin{align*}
    P_\root(W_k = x,\, (\Delta_k)_U = m)
    = \sum_{l = 0}^{\infty} 
       P_\root(W_{k-1} = x^{-},\, \chi_U(e_{k-1}) = l,\, W_k = x,\, \chi_U(e_{k}) = l + m).
\end{align*}
Now consider the numerator
\begin{align*}
    P_\root(W_{k+1} = y,\, (\Delta_{k+1})_U = n,\, W_k = x,\, (\Delta_k)_U = m).
\end{align*}
Using $(\Delta_{k+1})_U = \chi_U(e_{k+1}) - \chi_U(e_{k})$ and partitioning on $\chi_U(e_{k-1})$ yields
\begin{align}
\label{EEE}
\begin{split}
    &P_\root(W_{k+1} = y, \  (\Delta_{k+1})_U = n, \  W_k = x, \ (\Delta_k)_U = m) \\
    &=P_\root (W_{k+1}=y, \ \chi_U(e_{k+1})-\chi_U(e_{k})=n, \ W_k=x, \  \chi_U(e_{k})-\chi_U(e_{k-1})=m)\\
    &= \sum_{l = 0}^{\infty} 
       P_\root(W_{k-1} = x^{-}, \ \chi_U(e_{k-1}) = l, \ W_k = x, \ \chi_U(e_{k}) = l + m, \ W_{k+1} = y, \ \chi_U(e_{k+1}) = l + m + n).
\end{split}
\end{align}
Then we want to calculate the inner probability in \eqref{EEE}. First, we want to condition on the event
\begin{align*}
    \left\{W_{k-1}=x^{-}, \ \chi_U(e_{k-1})=l, \ W_k=x, \ \chi_U(e_k)=l+m \right\}
\end{align*}
and apply the Markov property.
\begin{align*}
    &P_\root\left(W_{k-1}=x^{-}, \ \chi_U(e_{k-1})=l, \ W_k=x, \ \chi_U(e_k)=l+m, \ W_{k+1}=y, \ \chi_U(e_{k+1})=l+m+n \right)\\
    & \hspace{.2 in}=P_\root\left(W_{k+1}=y, \ \chi_U(e_{k+1})=l+m+n \mid W_{k-1}=x^{-},  \ \chi_U(e_{k-1})=l,  \ W_k=x ,  \ \chi_U(e_{k})=l+m \right) \\
    &  \hspace{.4 in} \times P_\root\left(W_{k-1}=x^{-}, \  \chi_U(e_{k-1})=l,  \ W_k=x, \ \chi_U(e_{k})=l+m \right)\\
    & \hspace{.2 in} =P_\root\left(W_{k+1}=y, \ \chi_U(e_{k+1})=l+m+n \mid W_k=x, \ \chi_U(e_{k})=l+m\right) \\
    &  \hspace{.4 in} \times P_\root\left(W_{k-1}=x^{-}, \  \chi_U(e_{k-1})=l, \ W_k=x, \ \chi_U(e_{k})=l+m \right).
\end{align*}
Turning back to \eqref{EEE}, we have
\begin{align*}
    &P_\root( W_{k+1} = y,\, (\Delta_{k+1})_U = n,\, W_k = x,\, (\Delta_k)_U = m ) \\
    &\hspace{.2 in}= \sum_{l = 0}^{\infty} 
       P_\root( W_{k-1} = x^{-},\ \chi_U(e_{k-1}) = l,\ W_k = x,\ \chi_U(e_{k}) = l + m,\ W_{k+1} = y,\ \chi_U(e_{k+1}) = l + m + n) \\
    &\hspace{.2 in}= \sum_{l = 0}^{\infty} 
       P_\root( W_{k+1} = y,\ \chi_U(e_{k+1}) = l + m + n \mid W_k = x,\ \chi_U(e_{k}) = l + m )\\
    &\hspace{.4 in}\times P_\root ( W_{k-1} = x^{-},\ \chi_U(e_{k-1}) = l, W_k = x,\ \chi_U(e_{k}) = l + m ) \\
    &\hspace{.2 in}= \frac{p(x, y)}{p\big(x, x^{-}\big)}
       \left( \frac{F\big(x, x^{-}\big)}{1 - F\big(x, x^{-}\big)} \right)
       \left( \frac{1 - F(y, x)}{F(y, x)} \right)
       S_U^{(n)}(y, x) \\
    &\hspace{.4 in}\times \sum_{l = 0}^{\infty} 
       P_\root( W_{k-1} = x^{-},\, \chi_U(e_{k-1}) = l,\, W_k = x,\, \chi_U(e_{k}) = l + m ),
\end{align*}
where the last equality follows from \eqref{TP}.

Collecting the above, we obtain
\begin{align}
\label{chchjdvvvbbv}
\begin{split}
        P_\root( W_{k+1} = &y, \ (\Delta_{k+1})_U = n \mid W_k = x, \ (\Delta_k)_U = m ) \\
    &= \frac{P_\root( W_{k+1} = y,\ (\Delta_{k+1})_U = n,\ W_k = x,\ (\Delta_k)_U = m )}
                 {P_\root ( W_k = x,\ (\Delta_k)_U = m )} \\
    &= \frac{p(x, y)}{p\big(x, x^{-}\big)}
       \left( \frac{F\big(x, x^{-}\big)}{1 - F\big(x, x^{-}\big)} \right)
       \left( \frac{1 - F(y, x)}{F(y, x)} \right)
       S_U^{(n)}(y, x).
\end{split}
\end{align}
It remains to verify the Markov property.
Let
\begin{align*}
    \bar{\mathcal{H}}_k
    =\bigcap_{j=1}^k
    \{W_j=x_j,(\Delta_j)_U=m_j\},
\end{align*}
where $x_k=x$, $m_k=m$, and
$\mathbb{P}_r(\bar{\mathcal{H}}_k)>0$.
Writing $s_k=\sum_{j=1}^k m_j$, we have, by
Proposition~\ref{transition prob. d} and \eqref{TP},
\begin{align*}
    &\mathbb{P}_\root\big(
    W_{k+1}=y,(\Delta_{k+1})_U=n
    \mid\bar{\mathcal{H}}_k\big)\\
    &=\sum_{l=0}^{\infty}
    \mathbb{P}_\root\big(
    W_{k+1}=y,\chi_U(e_{k+1})=l+s_k+n
    \mid\bar{\mathcal{H}}_k,\chi_U(e_0)=l\big)\\
    &\qquad\qquad\times
\mathbb{P}_\root\big(\chi_U(e_0)=l\mid\bar{\mathcal{H}}_k\big)\\
    &=\sum_{l=0}^{\infty}
    \mathbb{P}_r\big(
    W_{k+1}=y,\chi_U(e_{k+1})=l+s_k+n
    \mid W_k=x,\chi_U(e_k)=l+s_k\big)\\
    &\qquad\qquad\times  \mathbb{P}_\root\big(\chi_U(e_0)=l\mid\bar{\mathcal{H}}_k\big)\\
    &=\frac{p(x,y)}{p(x,x^-)}
    \left(\frac{F(x,x^-)}{1-F(x,x^-)}\right)
    \left(\frac{1-F(y,x)}{F(y,x)}\right)
    S_U^{(n)}(y,x)\\
    &\qquad\qquad\times
    \sum_{l=0}^{\infty}
\mathbb{P}_\root\big(\chi_U(e_0)=l\mid\bar{\mathcal{H}}_k\big)\\
    &=\frac{p(x,y)}{p(x,x^-)}
    \left(\frac{F(x,x^-)}{1-F(x,x^-)}\right)
    \left(\frac{1-F(y,x)}{F(y,x)}\right)
    S_U^{(n)}(y,x)\\
    &=\mathbb{P}_\root\big(
    W_{k+1}=y,(\Delta_{k+1})_U=n
    \mid W_k=x,(\Delta_k)_U=m\big).
\end{align*}
This establishes the Markov property and completes
the proof.

\end{proof}

Fix $U \in \mathcal{C}$. For the above transition probability \eqref{chchjdvvvbbv}, let $C(x) =C_V$ and $C(y)=C_D$, where $y^{-} = x$ and $D=\Phi(V) B$ for some $B \in \M^b$. Then
\begin{align*}
    F(x, x^{-}) = F_V, \quad F(y,x)=F_D
\end{align*}
and we denote
\begin{align*}
     S_U^{D,n} =  S_U^{(n)}(y, x) . 
\end{align*}
Moreover, for admissible transition $D=\Phi(V) B$,
\begin{align*}
    \frac{p(x, y)}{p\big(x, x^{-}\big)} = \frac{k_D^{+}}{k_V^{-}}.
\end{align*}
According to \eqref{eq:F_i_sec4}, $\frac{F(x, x^{-})}{1 - F(x, x^{-})}$ and $\frac{1 - F(y, x)}{F(y, x)}$ depend on the cone types of $T_x$ and $T_y$, respectively. 
Moreover, $S^{(n)}_U(y, x)$ depends only on $n$, $U$, and the cone type of $T_y$ from \eqref{S_i_def_general}. Given all of the above, we conclude that the transition probability 
\begin{align*}
    P_\root(W_{k+1}=y,\ \left(\Delta_{k+1}\right)_U=n \mid W_k=x, \  (\Delta_k)_U=m)
\end{align*}
depends only on $n$, $U$, and the cone types of $T_x$ and $T_y$. 
Therefore, we can factorize with respect to the cone types, which implies that 
\begin{align*}
    \left(C(W_k),\left(\Delta_k\right)_U\right)_{k \geq 1}
\end{align*}
forms a Markov chain on $\mathcal{E}_U$, where
\begin{align*}
    \mathcal{E}_U:=\{(C_V,n): V \in \mathcal{C}, n \in \mathbb{Z}_{\geq 0}, S_U^{V,n}>0 \}.
\end{align*}
The transition probability for $\left(C(W_k),\left(\Delta_k\right)_U\right)_{k \geq 1} $ is, for any admissible transition from $V \in \mathcal{C}$ and $D= \Phi(V) B \in \mathcal{C}$,
\begin{align*}
    \tilde{\mathrm{q}}((C_V, m),(C_D, n)) :&=P_\root(C(W_{k+1})=C_D, (\Delta_{k+1})_U=n \mid C(W_k)=C_V,(\Delta_k)_U=m)\\
    &=\frac{k_D^{+}}{k_V^{-}} \cdot \frac{F_V}{1-F_V} \cdot \left( \frac{1-F_D}{F_D} \right) \cdot S_U^{D,n}\\
    &=\frac{k_D^{+}}{k_V^{-}} \cdot \frac{F_V}{1-F_V} \cdot (1-F_D) \cdot \frac{S_U^{D,n}}{S_U^D}\\
    &= \mathcal{V}_{V,D} \cdot \frac{S_U^{D,n}}{S_U^D} >0,
\end{align*}
where we define $S_U^{D,n} : = S_U^{(n)}(x(D),x)$ for any admissible state $x(D)$ and use $S_U^D = F_D$ from \eqref{S_i_def_general} in the last equality and 
\begin{align*}
    \{\mathcal{V}_{V,D}\}_{V,D\in \mathcal{C}}
\end{align*}
are the transition probabilities of the Markov chain $\left(C(W_k)\right)_{k \geq 1}$, as defined in \eqref{general_M_matrix}.
With these probabilities in hand, we obtain the following proposition.
\begin{proposition}
\label{prop:lkdjafj}
    Fix $U \in \mathcal{C}$. The bi-variate process $\left(C(W_k), (\Delta_k)_U\right)_{k \geq 1}$ is an irreducible positive recurrent Markov chain on $\mathcal{E}_U$. Its stationary probability measure $\tilde{\sigma}$ is given by
    \begin{align*}
        \tilde{\sigma}(C_V, n) = \bar{\pi}_V \frac{S_U^{V,n}}{S_U^V}, \quad \text{for all } (C_V, n) \in \mathcal{E}_U,
    \end{align*}
    where $\bar{\pi}_V$ denotes the limiting proportion of cone type $C_V$ (equivalently, the limiting fraction of monomer block $V$, as characterized in Theorem~\ref{thm:proportion}).
\end{proposition}

\begin{proof}
Fix $U \in \mathcal{C}$, and recall that
\begin{align*}
    \mathcal{E}_U:=\{(C_V,n): V \in \mathcal{C}, n \in \mathbb{Z}_{\geq 0}, S_U^{V,n}>0 \}.
\end{align*}
We first establish irreducibility. Given $(C_V,m), (C_D,n) \in  \mathcal{E}_U$,
irreducibility of the cone type chain provides a path
\begin{align*}
    C_V=C_{V_0}, C_{V_1},\cdots,C_{V_q}=C_D
\end{align*}
such that $\mathcal{V}_{V_{j-1},V_j}> 0$ for every $1 \leq j \leq q$. For each intermediate state $C_{V_j}$, choose $n_j$ with $S_U^{V_j,n_j} > 0$, and take $n_q = n$. Since
\begin{align*}
    \tilde{\mathrm{q}}((C_{V_{j-1}}, n_{j-1}),(C_{V_j}, n_j)) = \mathcal{V}_{V_{j-1},V_j} \frac{S_U^{V_j, n_j}}{S_U^{V_j}} > 0,
\end{align*}
the process is irreducible.

It is also straightforward to verify that $\tilde{\sigma}$ is a stationary probability measure.
\begin{itemize}
    \item $\tilde{\sigma}$ is a probability measure:
    \begin{align*}
        \sum_{(C_V, n) \in  \mathcal{E}_U} \tilde{\sigma}(C_V, n)
        = \sum_{V \in \mathcal{C}} \sum_{n \in \mathbb{Z}_{\ge 0}} \bar{\pi}_V \frac{S_U^{V,n}}{S_U^V} = \sum_{V \in \mathcal{C}}\bar{\pi}_V =1.
    \end{align*}
    \item $\tilde{\sigma}$ is a stationary probability measure: for any $(C_D, n) \in \mathcal{E}_U$,
    \begin{align*}
        \sum_{(C_V, m) \in  \mathcal{E}_U} \tilde{\sigma}(C_V, m) \tilde{q}((C_V, m), (C_D, n)) &= \sum_{V \in \mathcal{C}} \sum_{m \in \mathbb{Z}_{\ge 0}} \bar{\pi}_V \frac{S_U^{V,m}}{S_U^V} \cdot \mathcal{V}_{V,D} \cdot \frac{S_U^{D,n}}{S_U^D} \\
        &=\sum_{V \in \mathcal{C}}  \bar{\pi}_V   \mathcal{V}_{V,D} \frac{S_U^{D,n}}{S_U^D}  \sum_{m \in \mathbb{Z}_{\ge 0}} \frac{S_U^{V,m}}{S_U^V} \\
        &=\bar{\pi}_D \frac{S_U^{D,n}}{S_U^D} =\tilde{\sigma}(C_D, n) >0,
    \end{align*}
\end{itemize}
where we used that $\bar{\pi}$ satisfies the stationary equation for the base cone-type Markov chain $\left(C(W_k)\right)_{k \ge 1}$, i.e.,
\begin{align*}
    \bar{\pi}_D = \sum_{V \in \mathcal{C}} \bar{\pi}_V \mathcal{V}_{V,D}.
\end{align*}
Since there exists a positive stationary probability measure for $\left(C(W_k), (\Delta_k)_U\right)_{k \geq 1} $, $\left(C(W_k), (\Delta_k)_U\right)_{k \geq 1}$ is positive recurrent and the proof of Proposition \ref{prop:lkdjafj} is complete.
\end{proof}

Finally, we need the expectation of $(\Delta_k)_U$ under the stationary distribution just computed.  For that purpose, consider the projection $g_U: \mathcal{E}_U \to \mathbb{Z}_{\ge 0},(C_V, n) \mapsto n$ for $\left(C(W_k), (\Delta_k)_U\right)_{k \geq 1}$. We have
\begin{align*}
    E_U: &= \int_{(C_V,n) \in  \mathcal{E}_U} g_U \ d \tilde{\sigma} =\sum_{(C_V,n) \in  \mathcal{E}_U} n \tilde{\sigma}(C_V, n) \\
    &=\sum_{(C_V,n) \in  \mathcal{E}_U} n \bar{\pi}_V \frac{S_U^{V,n}}{S_U^V}  = \sum_{V \in \mathcal{C}} \sum_{n=0}^\infty n \bar{\pi}_V \frac{S_U^{V,n}}{S_U^V} \\
    &=\sum_{V \in \mathcal{C}} \bar{\pi}_V \frac{(S_U^V)^{\prime}}{S_U^V} \\
    &\leq \sum_{V \in \mathcal{C}} \bar{\pi}_V  \frac{F_V^{\prime}}{F_V} \tag{by \eqref{S_i_def_general}}\\
    &< \infty.
\end{align*}
By the ergodic theorem for positive recurrent Markov chains, almost surely, for each $U \in \mathcal{C}$,
\begin{align*}
    \lim_{k\to\infty}\frac{\chi_U(e_k)-\chi_U(e_0)}{k}
    = \lim_{k\to\infty}\frac{1}{k}\sum_{j=1}^k g_U\bigl(C(W_j),(\Delta_j)_U\bigr)
    = E_U < \infty.
\end{align*}
Moreover, since $e_0<\infty$ almost surely,
\begin{align*}
    \lim_{k\to\infty}\frac{\chi_U(e_0)}{k}=0.
\end{align*}
Combining the previous two points yields the almost sure limit
\begin{align}
\label{ergodic general d}
    \lim_{k\to\infty}\frac{\chi_U(e_k)}{k}=E_U<\infty.
\end{align}
Note that this result pertains to the boundary process.  Hence, we must shift it to the embedded chain $Z$.

We recall the following integer-valued random variables
\begin{align*}
    \boldsymbol{\hat k}(n)=\max \left\{k: e_k \leq n\right\}.
\end{align*}
We have the following almost sure limits from \cite{woess2009denumerable}, 
\begin{align*}
    \boldsymbol{\hat k}(n) \to \infty, \quad \frac{e_{\boldsymbol{\hat k}(n)+1}}{e_{\boldsymbol{\hat k}(n)}} \to 1, \quad \frac{\chi_U \left(e_{\boldsymbol{\hat k}(n)+1} \right)}{\chi_U \left(e_{\boldsymbol{\hat k}(n)} \right) } \to 1,
\end{align*}
so that
\begin{align*}
    &0\leq\frac{n-e_{\boldsymbol{\hat k}(n)}}{n} \leq \frac{e_{\boldsymbol{\hat k}(n)+1}-e_{\boldsymbol{\hat k}(n)}}{n} \leq \frac{e_{\boldsymbol{\hat k}(n)+1}-e_{\boldsymbol{\hat k}(n)}}{e_{\boldsymbol{\hat k}(n)}} \to 0,\\
    &0\leq\frac{\chi_U(n)-\chi_U \left(e_{\boldsymbol{\hat k}(n)} \right)}{\chi_U(n)} \leq \frac{\chi_U \left(e_{\boldsymbol{\hat k}(n)+1} \right)-\chi_U \left(e_{\boldsymbol{\hat k}(n)} \right)}{\chi_U(n)} \leq \frac{\chi_U \left(e_{\boldsymbol{\hat k}(n)+1} \right)-\chi_U \left(e_{\boldsymbol{\hat k}(n)} \right)}{\chi_U \left(e_{\boldsymbol{\hat k}(n)} \right)} \to 0.
\end{align*}
Then for each $U \in \mathcal{C}$, we have as $n \to \infty$, almost surely,
\begin{align*}
    \frac{e_{\boldsymbol{\hat k}(n)}}{n} \to 1, \quad \frac{\chi_U \left(e_{\boldsymbol{\hat k}(n)} \right)}{\chi_U(n)} \to 1,
\end{align*}
so that for each $U \in \mathcal{C}$,
\begin{align}
\label{diofhdiuacher}
\begin{split}
    \lim_{n \to \infty} \frac{\chi_U(n)}{n} 
    &= \lim_{n \to \infty} \frac{\chi_U(n)}{\chi_U \left(e_{\boldsymbol{\hat k}(n)} \right)} \cdot \frac{\chi_U \left(e_{\boldsymbol{\hat k}(n)} \right)}{e_{\boldsymbol{\hat k}(n)}} \cdot \frac{e_{\boldsymbol{\hat k}(n)}}{n} = \lim_{n \to \infty} \frac{\chi_U \left(e_{\boldsymbol{\hat k}(n)} \right)}{e_{\boldsymbol{\hat k}(n)}} \\
    &= \lim_{k \to \infty} \frac{\chi_U(e_{k})}{e_k} = \lim_{k \to \infty} \frac{\chi_U(e_{k})}{k} \cdot \frac{k}{e_k} =E_U \cdot \bar{v} < \infty,
\end{split}
\end{align}
where the final equality follows from both  \eqref{ergodic general d} and \cite[Theorem~9.100]{woess2009denumerable}.
Hence, the existence of the limit has been verified.

\section{Proof of Lemma~\ref{middle term lemma}}
\label{Proof_prop:ni_ratio_general}

By definition of $\{\chi_U(n)\}_{U \in \mathcal{C}}$ in \eqref{eq:cone_counts}, 
\begin{align*}
    \sum_{U \in \mathcal{C}} \chi_U(n) + \chi_\root(n) = n + 1.
\end{align*}
From \cite[Section 2]{Nagnibeda2002RWOT}, since the process is transient,
\begin{align*}
    \lim_{n\to \infty} \frac{\mathbb{E}_{\root}[\chi_\root(n)]}{n} = 0.
\end{align*}
Consequently, 
\begin{align*}
    \lim_{n \to \infty} \sum_{U \in \mathcal{C}} \frac{\mathbb{E}_{\root}[\chi_U(n)]}{n} 
    = \lim_{n \to \infty} \frac{n+1-\mathbb{E}_{\root}[\chi_\root(n)]}{n} = 1,
\end{align*}
We define the truncated Green function
\begin{align*}
    G_n(\root,x) := \sum_{l=0}^n p^{(l)}(\root,x),
\end{align*}
with $G_n(\root,x): =0$ for $n < 0$. For each memory block $A \in \M^a$, let
\begin{align*}
    S_A(n) := \sum_{h=0}^n \sum_{\substack{|x|=h \\ \Phi(x)=A}} \frac{G_n(\root,x)}{q(x)}.
\end{align*}
Here the root is included and $\Phi(\root)=\root$. We write 
\begin{align*}
    S(n)= \left(S_A(n)\right)_{A \in \M^a}
\end{align*}
for the corresponding row vector. For an admissible state $y=x(AB)$ with $x \in \mT$, let
\begin{align*}
    f_{AB}^{(j)} = f^{(j)}(y,x).
\end{align*}
Reversibility gives
\begin{align*}
    p^{(l)}(\root,y)&=\frac{\mu(y)}{\mu(\root)} p^{(l)}(y,\root)  \tag{See Corollary 5.5 in \cite{anderson2026mathematical}} \\
    &=\frac{\mu(y)}{\mu(\root)} \sum_{j=1}^l f_{AB}^{(j)} p^{(l-j)}(x,\root) \\
    &=\frac{\mu(y)}{\mu(x)} \sum_{j=1}^l f_{AB}^{(j)} p^{(l-j)}(\root,x) .
\end{align*}
Using
\begin{align*}
    \frac{\mu(y)}{\mu(x)}=\frac{p(x, y)}{p(y, x)}=\frac{q_{A B}}{q(x)} \frac{k_{A B}^{+}}{k_{A B}^{-}},
\end{align*}
and summing over $l \leq n$, we obtain
\begin{align*}
    G_n(\root,y)= \frac{q_{A B}}{q(x)} \frac{k_{A B}^{+}}{k_{A B}^{-}}\sum_{j \geq 1} f_{AB}^{(j)} G_{n-j}(\root,x) .
\end{align*}
Then we have
\begin{align*}
\mathbb{E}_{\root}\left[\chi_{A B}(n)\right] & =\sum_{\substack{y \neq \root \\
C(y)=C_{A B}}} G_n(\root, y) \\
& =q_{A B} \frac{k_{A B}^{+}}{k_{A B}^{-}} \sum_{j \geq 1} f_{A B}^{(j)} \sum_{\Phi(x)=A} \frac{G_{n-j}(\root, x)}{q(x)} .
\end{align*}
Since
\begin{align*}
    \omega_{A B}=\frac{k_{A B}^{+}}{k_{A B}^{-}} \sum_{j \geq 1} f_{A B}^{(j)} ,
\end{align*}
we can write
\begin{align*}
\mathbb{E}_{\root}\left[\chi_{A B}(n)\right]= & q_{A B} \frac{k_{A B}^{+}}{k_{A B}^{-}}\left(\sum_{j \geq 1} f_{A B}^{(j)}\right)\left(\sum_{\Phi(x)=A} \frac{G_n(\root, x)}{q(x)}\right) \\
& -q_{A B} \frac{k_{A B}^{+}}{k_{A B}^{-}} \sum_{j \geq 1} f_{A B}^{(j)} \sum_{\Phi(x)=A} \frac{G_n(\root, x)-G_{n-j}(\root, x)}{q(x)} \\
&= q_{A B} \omega_{A B} S_A(n)-\varepsilon_{A B}(n),
\end{align*}
where
\begin{align*}
    \varepsilon_{A B}(n): = q_{A B} \frac{k_{A B}^{+}}{k_{A B}^{-}} \sum_{j \geq 1} f_{A B}^{(j)} \sum_{\Phi(x)=A} \frac{G_n(\root, x)-G_{n-j}(\root, x)}{q(x)}.
\end{align*}
Moreover, let
\begin{align*}
    q_{\min}:=\min_{x \in \mT} q(x) > 0.
\end{align*}
For each $j \geq 1$,
\begin{align*}
    \sum_{\Phi(x)=A} \frac{G_n(\root, x)-G_{n-j}(\root, x)}{q(x)} \leq \frac{1}{q_{\min}} \sum_{l=\max \{0, n-j+1\}}^n \sum_{x \in \mT} p^{(l)}(\root, x) \leq \frac{j}{q_{\min}}.
\end{align*}
Consequently,
\begin{align*}
    0 \leq \varepsilon_{A B}(n) \leq \frac{q_{A B}}{q_{\min}} \frac{k_{A B}^{+}}{k_{A B}^{-}} F_{A B}^{\prime}, \quad F_{A B}^{\prime}:=\sum_{j \geq 1} j f_{A B}^{(j)}<\infty,
\end{align*}
where $ F_{A B}^{\prime} < \infty$ follows from \cite[Lemma 9.98]{woess2009denumerable}. Since the upper bound is independent of $n$, we have
\begin{align}
\label{chi_AB_11111}
\mathbb{E}_{\root}\left[\chi_{A B}(n)\right]
= q_{A B} \omega_{A B} S_A(n)+O(1).
\end{align}
Also, we have
\begin{align}
\label{S_A_prime_qqqqq}
    S_{A^{\prime}}(n)=\mathbf{1}_{\left\{A^{\prime}=\root\right\}} \frac{G_n(\root, \root)}{q(\root)}+\sum_{\substack{A B \in \mathcal{C} \\ \Phi(A B)=A^{\prime}}} \frac{\mathbb{E}_\root \left[\chi_{A B}(n)\right]}{q_{A B}} .
\end{align}
Combining \eqref{chi_AB_11111} and \eqref{S_A_prime_qqqqq}, and using $G_n(\root, \root) \leq G(\root, \root)< \infty$, we have
\begin{align}
\label{fdjgijfofowfe}
    S(n)=S(n) M+O(1).
\end{align}
By \eqref{diofhdiuacher}, almost surely,
\begin{align*}
    \lim _{n \to \infty} \frac{\chi_{A B}(n)}{n}=E_{A B} \bar{v} < \infty,
\end{align*}
where the limit is deterministic. Since $0 \leq \frac{\chi_{A B}(n)}{n} \leq 1$, the bounded convergence theorem gives
\begin{align}
\label{cjigohjojyo}
    \theta_{A B}:=\lim _{n \to \infty} \frac{\mathbb{E}_\root \left[\chi_{A B}(n)\right]}{n}=E_{A B} \bar{v} .
\end{align}
Dividing \eqref{S_A_prime_qqqqq} by $n$ and passing to the limit yields
\begin{align*}
    \lim _{n \to \infty} \frac{S(n)}{n} = \hat{s}, \quad \hat{s}_{A^{\prime}} = \sum_{\substack{A B \in \mathcal{C} \\ \Phi(A B)=A^{\prime}}} \frac{\theta_{A B}}{q_{A B}} .
\end{align*}
Furthermore, dividing \eqref{fdjgijfofowfe} by $n$ and passing to the limit gives $\hat{s} = \hat{s} M$.
By the Perron-Frobenius theorem and \eqref{fvuierfueowde},
\begin{align*}
    \hat{s}= c \ell^\top
\end{align*}
for some $c \geq 0$.
We obtain
\begin{align*}
\frac{n+1-G_n(\root,\root)}{n} = \frac{1}{n} \sum_{A \in \M^a} \sum_{B \in \M^b} \mathbb{E}_{\root}\left[\chi_{A B}(n)\right]
=\frac{1}{n}  \sum_{A \in \M^a} \sum_{B \in \M^b} q_{A B} \omega_{A B} S_A(n)  + O(\frac{1}{n}).
\end{align*}
Taking $n \to \infty$, we obtain
\begin{align*}
    c=\left(\sum_{A \in \M^a} \sum_{B \in \M^b} q_{A B} \omega_{A B} \ell_A\right)^{-1}.
\end{align*}
It follows that
\begin{align}
\label{jdiosfherodw}
     \lim_{n \to \infty}\frac{\mathbb{E}_{\root}\left[\chi_{A B}(n)\right]}{n} = \frac{q_{A B} \omega_{A B} \ell_A}{\sum_{A^{\prime} \in \M^a} \sum_{B^{\prime} \in \M^b} q_{A^{\prime} B^{\prime}} \omega_{A^{\prime} B^{\prime}} \ell_{A^{\prime}}}.
\end{align}
Combining \eqref{diofhdiuacher}, \eqref{cjigohjojyo} and \eqref{jdiosfherodw}, we have almost surely,
\begin{align*}
    \lim _{n \to \infty} \frac{\chi_{A B}(n)}{n} = \frac{q_{A B} \omega_{A B} \ell_A}{\sum_{A^{\prime} \in \M^a} \sum_{B^{\prime} \in \M^b} q_{A^{\prime} B^{\prime}} \omega_{A^{\prime} B^{\prime}} \ell_{A^{\prime}}}.
\end{align*}

\end{document}